\documentclass[11pt,oneside,reqno,british]{amsart}

\usepackage{geometry} 
\usepackage{euscript}

\usepackage[pagebackref,colorlinks,linkcolor=blue,citecolor=blue,urlcolor=blue,hypertexnames=true]{hyperref}
\usepackage{amsrefs}
\usepackage{graphicx} 
\usepackage{epstopdf}
\usepackage{amscd}
\usepackage{array} 
\usepackage{verbatim} 
\usepackage{amssymb}
\usepackage{amsmath}
\usepackage{amsthm}
\usepackage{calrsfs}
\usepackage[T1]{fontenc}
\usepackage[latin9]{inputenc}
\usepackage{color}
\usepackage{babel}
\usepackage{mathtools}
\usepackage{amstext}
\usepackage{amsthm}
\usepackage{amssymb}
\usepackage{calrsfs}
\usepackage{graphicx}
\usepackage{color}
\usepackage{perpage}
\usepackage{upquote}
\usepackage{bbm}
\usepackage[shortlabels]{enumitem}
\usepackage{stmaryrd} 
\usepackage{extarrows} 
\usepackage{romanbar}
\usepackage{nicefrac}

\newtheorem{theorem}{Theorem}
\newtheorem*{theorem*}{Theorem}
\newtheorem{lem}{Lemma}
\newtheorem{prop}{Proposition}

\newtheorem{cor}{Corollary}
\newtheorem*{cor*}{Corollary}
\newtheorem{question}{Question}
\newtheorem*{question*}{Question}

\theoremstyle{remark}
\newtheorem{note}{Remark}
\newtheorem*{note*}{Remark}

\allowdisplaybreaks
\MakePerPage{footnote}
\gdef\SetFigFontNFSS#1#2#3#4#5{} 
\gdef\SetFigFont#1#2#3#4#5{} 
\def\clap#1{\hbox to 0pt{\hss#1\hss}}

\newcommand{\EE}{\mathbb{E}}
\newcommand{\NN}{\mathbb{N}}
\newcommand{\PP}{\mathbb{P}}
\newcommand{\RR}{\mathbb{R}}
\newcommand{\ZZ}{\mathbb{Z}}
\newcommand{\brmul}{\discretionary{\mbox{$\,\cdot$}}{}{}}
\newcommand{\eps}{\varepsilon}

\DeclareMathOperator{\len}{len}

\DeclareMathOperator{\supp}{supp}

\DeclareMathOperator{\Cay}{Cay}

\newcommand{\uu}[1]{\begingroup\underline{#1}\endgroup}

\makeatletter
\ifdefined\andify
\renewcommand{\andify}{%
  \nxandlist{\unskip, }{\unskip{} \@@and~}{\unskip{} \@@and~}}
\def\author@andify{%
  \nxandlist {\unskip ,\penalty-1 \space\ignorespaces}%
    {\unskip {} \@@and~}%
    {\unskip \penalty-2 \space \@@and~}%
}
\fi
\makeatother

\title{Harmonic functions with gradient going to zero}

\author{Gideon Amir}
\email{gidi.amir@gmail.com}
\address{Bar-Ilan University, Ramat Gan 52900, Israel}
\author{Maria Gerasimova}
\email{mari9gerasimova@mail.ru}
\address{University of M{\"u}nster, 48149, M{\"u}nster, Germany}
\author{Gady Kozma}
\email{gady.kozma@weizmann.ac.il}
\address{The Weizmann Institute of Science, Rehovot 76100, Israel}
\date{}

\date{}

\begin{document}
\begin{abstract}
We study harmonic functions whose gradients vanish at infinity. We show that on a transitive graph, the space of such functions modulo constants is either trivial or infinite-dimensional, and establish nonexistence results for product graphs and wreath products over $\mathbb Z$.  We construct two amenable examples admitting nonconstant harmonic functions with vanishing gradients: the five-dimensional lamplighter $\mathbb Z_2\wr\mathbb Z^5$, which admits a bounded example, and a Liouville group, where the example is necessarily unbounded. These constructions answer a question of Gournay and distinguish vanishing gradients from gradients in $\ell^p$ for finite $p$.
\end{abstract}
\maketitle


\section{Introduction}
The topic of this paper is properties of harmonic functions which capture some shade of \emph{hyperbolicity}. The most well-known of those are Dirichlet functions, functions $h$ (on the vertices of a graph, especially Cayley graphs) which are harmonic (i.e.~$h(v)$ is equal to the average of $h$ on all the neighbours of $v$) and have $\nabla h\in \ell^2$, i.e.~the sum over all edges $(v,w)$ of $|h(v)-h(w)|^2$ is finite. The existence of nontrivial Dirichlet functions was studied extensively in probability and group theory (see e.g.~\cite{LyonsPeres}*{\S 9} and \cite{gromovBook}*{\S 8}). It is related to certain notions of \emph{group cohomology}, and we cover these relations in \S \ref{sec:prelim}. A natural generalisation is harmonic functions with $\nabla h\in\ell^p$ for some $1<p<\infty$.

There is an interesting contrast between hyperbolicity and \emph{amenability}. While Gromov hyperbolic groups cannot be amenable, weaker notions of hyperbolicity are not necessarily incompatible with amenability. A striking example is the result of Ol\textquotesingle{}shanskii, Osin and Sapir \cite{OOS} that there exists a \emph{lacunary hyperbolic} group which is amenable. While lacunary hyperbolicity is not the topic of this paper, the techniques of \cite{OOS} have been very useful for us.

Going back to harmonic functions, an old result of Cheeger and Gromov \cite{CheegerGromov} says that an amenable group cannot support a Dirichlet function. For harmonic functions with $\nabla h\in\ell^p$, $p> 2$, this question is still open. This prompted Gournay to ask for a weaker property. Can an amenable group support a harmonic function $h$ with $\nabla h\to 0$ at infinity? In this paper we answer this question in the positive. We construct two examples, the first is simply the 5-dimensional lamplighter and we show that it supports a harmonic function $h$ with $\nabla h\to 0$.

The second, far more complicated example is that of a \emph{Liouville} group which supports such a function. Recall that a graph is called Liouville if any bounded harmonic function is constant. But there is no immediate relation between $h$ being bounded and $\nabla h\to 0$, either can be true or false independently. The example is inspired by the example of \cite{OOS}. We remark that a Liouville group cannot support a nontrivial harmonic function $h$ with $\nabla h\in\ell^p$, for any $p$, by results of Gournay (see Theorem \ref{gournay} below).

We remark also that we give some examples of groups which do not support such a function in \S \ref{sec:no}. In particular, in \S \ref{sec:product} we show that any product of two infinite graphs does not support such a function. For us this result is part of the reason for calling this property ``weak hyperbolicity''.

\subsection{Proof sketch}\label{sec:asketch}

As already mentioned, the example of an amenable group with a harmonic function $h$ with $\nabla h\to 0$ is the 5-dimensional lamplighter (see exact definitions in \S\ref{sec:wreath}). The proof is based on the observation that the standard example of a bounded harmonic function already \emph{almost} satisfies what we want! The standard example of a bounded harmonic function $h$ on the lamplighter $\ZZ_2\wr\ZZ^d$, $d\ge 3$ is constructed as follows. One takes a group element $g$, starts a random walk on the group from $g$. Since $\ZZ^d$ is \emph{transient}, the lamp at $\uu 0$ is only visited finitely many times, and has a well-defined ``value at infinity''. Defining $h(g)$ to be the expectation of that value (for a random walk starting from $g$) one gets a bounded harmonic function.

Write our group element $g$ as $(\omega,\uu n)$, where $\omega\in\{0,1\}^{\ZZ^d}$ is the lamp configuration and $\uu n$ is the position of the walker. When we said that $h$ ``almost'' satisfies $\nabla h\in c_0$ what we meant was that $\nabla h\to 0$ as $\uu n\to\infty$ (which is easy to check, again from transitivity). So we need to fix the function to identify ``cheaters'' --- $(\omega,\uu n)$ such that $\omega$ has large support but $\uu n$ is very close to $\uu 0$. And we have to do that by \emph{inspecting the configuration at time infinity}, as this is all the information in our possession. Rather than having $\nabla h$ small at the cheaters, we will simply make $h$ itself small there, which, of course, also makes $\nabla h$ small.

Here is where 5 dimensions are useful. We consider some annulus $\{r\le|\uu v|<2r\}$ such that $X\coloneqq (\supp \omega)\cap \{r\le|\uu v|<2r\}$ is not empty. If $|X|>r^{2.5}$ then this will be visible at time infinity, because a typical walker only spends $r^2$ time in the annulus, so it will not be able to turn off a significant amount of $X$, and at time infinity we would be able to see too many lamps at this scale.

If, on the other hand, $|X|\le r^{2.5}$ then, because we are in 5 dimensions, $X$ is not typically hittable by a random walk. What we will see at time infinity is typically a \emph{disconnected} configuration at scale $r$ i.e. two or more groups of lamps with huge lamp-free areas between them. This, again, is not what a random walk starting from, say, the group identity would leave.

The exact details start at page \pageref{pg:defll}. We will define two quantities, $\mathcal{N}$ (to punish configurations which are too large at some scale) and $\mathcal{C}$ (to punish configurations which are disconnected at some scale) and define $h$ to be the value of their product at infinity.

\subsection{The Liouville example} To construct a Liouville group with a $c_0$ harmonic function, one cannot examine typical behaviour at infinity because that makes no sense. A standard replacement is to consider \emph{atypical} events at \emph{finite} times. In other words, one defines, for every $r$, a stopping time $T_r$, an atypical event $E_r$ and a normalizing constant $a_r$ and considers the functions
\[
h_r(g)=a_r\PP^g(\textrm{the random walk satisfies $E_r$ at time $T_r$}),
\]
where $\PP^g$ indicates that the random walk started from $g$. The functions $h_r$ would be \emph{locally harmonic} and a pointwise limit as $r\to\infty$ would be globally harmonic. See \cites{BDCKY, AK} for example uses of this idea.

We tried a similar approach with the two dimensional lamplighter and failed to find an appropriate event $E_r$. \emph{We do not know if the two dimensional lamplighter supports a harmonic function with $c_0$ gradient or not, and we find this an interesting question}. Inspired by \cite{OOS} we replaced the two dimensional lamplighter with the following group. Take an infinitely-generated 2-step nilpotent group, index the generators by $\ZZ^2$ and let $\ZZ^2$ act on it by translating the generators. The semidirect product is our group. It is similar to the two-dimensional lamplighter in many respects, but random walk on it preserves much more information about its $\ZZ^2$ projection than the lamplighter does. In the lamplighter, going to a certain vertex $\uu{v}$, turning on the lamp there, then going to a second vertex $\uu{w}$ and turning the lamp on there, does not preserve the order in which $\uu{v}$ and $\uu{w}$ were visited. But in our semidirect product, the generators $a_{\uu{v}}$ and $a_{\uu{w}}$ do not commute, so some trace of the order in which $\uu{v}$ and $\uu{w}$ were visited is left.

The atypical events $E_r$ that we will consider are that the random walk moved away from zero fast. Concretely, we are interested in the event that there are no times $t<s$ such that the two dimensional projection $\delta$ of the random walk on the group satisfies $\lvert \delta(s) \rvert < \frac{1}{K}\lvert \delta(t) \rvert$ for an appropriate large constant $K$. To put it bluntly, $\delta$ is ``ballistic in scales''. It turns out that by examining the group element after exiting a large ball one can determine (with high probability) whether this event happened, as well as whether the starting configuration was a ``cheater'' (which, as in the previous construction, means a large group element whose $\ZZ^2$ projection is small). The details are in \S \ref{sec:Liouville}.




\subsection*{Acknowledgements}
During the time of this project GA was supported by Israel Science Foundation grants \#575/16 and \#957/20 and Binational Science Foundation grant 2024051. MG was supported by Israel Science Foundation grants \#575/16 and \#957/20 while being in Israel and by the DFG --- Project-ID 427320536 --- SFB 1442, and under Germany's Excellence Strategy EXC 2044 390685587, Mathematics M\"unster: Dynamics-Geometry-Structure. GK was supported by Israel Science Foundation grants \#607/21 and \#2081/25, by Binational Science Foundation grant 2024051 and by the Jesselson Chair.

\section{Preliminaries}\label{sec:prelim}

\subsection{\texorpdfstring{$\ell^p$}{lp}-cohomology in degree one}
Harmonic functions are closely related to cohomologies, so we will need to give some relevant definitions to show the context of the questions we are interested in.
Let $\mathbb{K}= \mathbb{R}$ or $\mathbb{C}$.
Let $\Gamma=(V,E)$ be a graph with a set of vertices $V$ and a set of edges $E$. We will mostly consider graphs of bounded valency.
The gradient $\nabla:\mathbb{K}^V \to \mathbb{K}^E$ is defined by 
$$\nabla g(\gamma, \gamma')= g(\gamma')-g(\gamma).$$
The Banach space of $p$-Dirichlet functions $D^p(\Gamma)$ is the space of functions $f$ on $V$ such that ${\nabla f \in \ell^p(E)}$. Let us fix a vertex $v_0\in V$ and introduce the $D^p$-norm on the space $\mathbb{K}^V$:
$$||f||^p_{D^p(\Gamma)}=||\nabla f||^p_{\ell^p(E)}+|f(v_0)|^p.$$
If $\Gamma$ is a Cayley graph, it is convenient to choose the neutral element as $v_0$.
The $\ell^p$-\textit{cohomology in degree one} can be defined as the quotient:
$$\ell^p H^1(\Gamma):=(\ell^p(E) \cap \nabla\mathbb{K}^V)/ \nabla \ell^p(V).$$
Since this space is not always Hausdorff, sometimes it is more convenient to look at the \textit{reduced} $\ell^p$-\textit{cohomology}:
$$\underline{\ell^p H^1}(\Gamma):=(\ell^p(E) \cap \nabla\mathbb{K}^V)/\overline{\nabla \ell^p(V)}^{\ell^p(E)},$$
which is always Hausdorff.
Taking the primitives of these gradients one can also define the reduced cohomology as
$$\underline{\ell^p H^1}(\Gamma):=D^p(\Gamma)/ \overline{\ell^p(V)+\mathbb{K}}^{D^p}.$$
Let us mention that the $\ell^p$-cohomology is a quasi-isometric invariant (see \cite{elek1998coarse}, \cite{pansu1995cohomologie}).
\begin{theorem}[\'{E}lek, Pansu]
If two graphs of bounded valency $\Gamma$ and $\Gamma'$ are quasi-isometric, then they have the same $\ell^p$-cohomology (reduced or not).
\end{theorem}
This means that we can define an $\ell^p$-cohomology of a finitely generated group $G$ as 
$${\underline{\ell^pH^1}(G):=\underline{\ell^p H^1}(\Gamma)},$$
where $\Gamma$ is any Cayley graph of $G$.
Moreover, when G is a finitely generated group the reduced $\ell^p$-cohomology is isomorphic to the reduced cohomology $\overline{H^1}(G, \ell^p(G))$ of the left regular representation on $\ell^p(G)$ (we will not define the cohomology with respect to a representation, see \cite{puls2003group} or \cite{martin2007first} for that).

The following question dates back to Gromov \cite[\S 8.A\textsubscript{1}.(A\textsubscript{2}), p.~226]{gromovBook}
\begin{question}
Let $G$ be an amenable group. Is it true that $\underline {\ell^p H^1}(G)=\{0\}$ for all $1<p<\infty$?
\end{question}
We remark that the original question concerns cohomology in all degrees. Another remark is about the boundary $p$-s. The case $p=1$ is slightly different and when $p=\infty$ this is false: any infinite graph $\Gamma$ has $\underline{\ell^{\infty}H^1}(\Gamma)\neq \{0\}$ (for details see Appendix A in \cite{gournay2015boundary}).

The following connection between the reduced $\ell^p$-cohomology and harmonic functions was shown in \cite{gournay2020} (we give a simplified version).
\begin{theorem}[Gournay] \label{gournay}
Let $\Gamma$ be a Cayley graph with superpolynomial growth. Then 
\begin{enumerate}
\item if $\Gamma$ has no nonconstant bounded harmonic functions whose gradient is in $\ell^p(E)$ then for all $q$ such that $q < p$ we have $\underline{\ell^qH^1}(\Gamma)=\{0\}$;
\item if $\Gamma$ has a nonconstant (bounded or not) harmonic function whose gradient is in $\ell^p(E)$ then $\underline{\ell^pH^1}(\Gamma) \neq \{0\}$.
\end{enumerate}
\end{theorem}
(see also \cite{gournay2015boundary} for similar results for general graphs).
It was shown that many groups do not have nonconstant harmonic functions with gradient in $\ell^p$ for $1\leq p <\infty$. These examples include Liouville groups, lamplighters on $\mathbb{Z}^d$ with amenable lamp states, some semi-direct products, groups with infinitely many finite conjugacy classes (see \cite{gournay2016harmonic}, \cite{gournay2015boundary}, \cite{gournay2016absence}). 
The following question was asked by Gournay in \cite{gournay2015boundary}.
\begin{question}
Is there an amenable group $G$ such that its Cayley graph has nonconstant harmonic functions with gradient in $c_0$?
\end{question}
A negative answer to this question would imply a positive answer to Gromov's question.
As already mentioned, our main result is that this is not the case (so Gromov's question remains open). 
\subsection{Wreath products.}\label{sec:wreath}
A primary construction that we will use in this paper is the wreath product of two groups. We recall here the definition and a basic property regarding laws of wreath products.

Let $G,H$ be two groups. The \emph{wreath product} (or \emph{lamplighter group}) $H\wr G$ is the semidirect product $\left(\bigoplus_{g\in G} H\right)\rtimes G$, where $G$ acts on $\bigoplus_{g\in G} H$ by permuting the indices, i.e.
$$g\cdot (h_a)_{a\in G}=(h_{g^{-1}a})_{a\in G}.$$
The group $G$ is called the \emph{base group} of $H\wr G$, and $H$ is called the \emph{lamp group} of $H\wr G$. Each element of $H\wr G$ can be written in the form $(L,g)$, where $g\in G$ is the \emph{lamplighter position}, and $L\in\bigoplus_{g\in G} H$ is the \emph{lamp configuration}. For an element $(L,g)$ we define its \emph{support} $\supp (L,g)=\{a\in G : L(a)\neq 1\}$.

It is well-known and easy to see that if $G$ and $H$ are both finitely-generated, so is $H\wr G$.
In this paper we will work with two standard sets of generators, the switch-or-move generators and the switch-move-switch generators. They are defined as follows. Let $S$ (``switch'') be a generating set for $H$ and $M$ (``move'') be a generating set for $G$. Let $\tilde S$ and $\tilde M$ be their natural embeddings into $H\wr G$, namely $\tilde S\coloneqq \{(\delta_1(s),1):s\in S\}$, where $\delta_1(s)$ is the function which is 1 ($H$'s unit) at all points except 1 ($G$'s unit), and there it takes the value $s$. Let $\tilde M=\{(\mathbbm{1},m):m\in M\}$. Then the switch-or-move generators (with respect to $S$ and $M$) are the set $\tilde S\cup \tilde M$ while the switch-move-switch generators are the set $\tilde S\tilde M\tilde S$. It is straightforward to check that both sets generate $H\wr G$ and that they are symmetric (assuming both $S$ and $M$ are symmetric).



\subsection{Notation}
For a graph $G=(E,V)$ and a function $f:V\to\RR$ we denote by $(\nabla f)(v)$ the vector $(f(w)-f(v))_{w\sim v}$. All our graphs will be regular, so we can consider $\nabla f$ as a function from $V$ to $\RR^d$ for some $d$. When we write $|\nabla f|$ we mean the $\ell^2$ norm on $\RR^d$. We denote by $c_0$ the space of functions $f$ on $G$ with $\lim_{v\to\infty} f(v)=0$. We will denote by $d$ the distance in our graph, and we will also use $d$ to denote distances between sets, so $d(v,A)\coloneqq\inf_{w\in A}d(v,w)$ and $d(A,B)\coloneqq \inf_{v\in A,w\in B}d(v,w)$. A path is a function $\gamma:\{1,\dotsc,\len \gamma\}\to V$. We will often use set notation for a path, like $d(x,\gamma)\coloneqq \inf_{t\in\{1,\dotsc,\len \gamma\}}d(x,\gamma(t))$. We will denote by $\gamma([s,t])$ the subpath of length $t-s+1$ from $\gamma(s)$ to $\gamma(t)$.

Most of our graphs will be lamplighters, and then vertices in $\ZZ^n$ also play an important role --- to distinguish between vertices of the lamplighter and of $\ZZ^d$ we will always underline the latter (so $g\in G$ but $\uu{v}\in\ZZ^n$). We denote by $B_r(\uu{v})$ the open ball $\{\uu{w}\in\ZZ^n: |\uu{v}-\uu{w}|<r\}$, with $|\cdot|$ again being the $\ell^2$ norm (in \S \ref{sec:Liouville} they will be called ``discs'' rather than ``balls''). We will not be as careful with $d$, using $d$ also for the graph distance on $\ZZ^n$. Hopefully no confusion will arise. We will denote by $c$ and $C$ constants whose value may change from line to line and even within the same line, with $c$ reserved for constants which are small enough and $C$ reserved for constants which are large enough. If we need to refer to a constant in particular we will either number it or use $C'$. So a value like $C_1$ is the same throughout the proof of a lemma or a theorem.

\section{No harmonic function with gradient in \texorpdfstring{$c_0$}{c0}}\label{sec:no}
We will start with the following easy fact.
\begin{prop} \label{sublinear}
If $\nabla h \in c_0$, then $h$ is sublinear.
\end{prop}
\begin{proof}
For any graph $\Gamma=(V,E)$ since $\nabla h\in c_0$, we have $\sup \limits_{e\in E}|\nabla h(e)|\le C$ for some $C>0$ and for any $\varepsilon>0$ the gradient $\lvert\nabla h\rvert\le \varepsilon$ outside of $B_{n(\varepsilon)}(0)$. Then for $x\in V$ such that $d(x,0)>n(\varepsilon)$ we have
$$|h(x)-h(0)|\le Cn(\varepsilon)+\varepsilon(d(x,0)-n(\varepsilon)).$$
Then $\limsup \limits_{d(x,0) \to \infty}\frac{|h(x)|}{d(x,0)}\leq \varepsilon.$ Since this inequality holds for any $\varepsilon>0$, $h$ is sublinear.
\end{proof}\
The following observation might be known to experts.
\begin{prop} The space of harmonic functions with $c_0$ gradient on an arbitrary transitive graph $G$, modulo constants, is either trivial or has infinite dimension.
\end{prop}
\begin{proof}
  Let $X$ be the space of harmonic functions with gradient in $c_0$, modulo constants. Let us assume that $\dim X=n>0$ and let us take a nonconstant harmonic function $f$ such that $\nabla f \in c_0$. Without loss of generality we can assume that $\max_{e\in E}|\nabla f(e)|=|\nabla f(e_0)|=1.$ Let
  \[
  E_0=\Big\{e\in E:\left|\nabla f(e)\right| \geq \frac{1}{n+1}\Big\}.
  \]
We take automorphisms $\phi_i, i=0, \dots,n$ of $G$ such that $\phi_i (E_0) \cap \phi_j (E_0) = \emptyset$ for $i \neq j$. Let us show that the shifts of $f$ by $\phi_i$ (which are all harmonic) are linearly independent modulo constants. We consider $h=\sum_{i=0}^n c_i(f\circ\phi_i^{-1})$, with not all $c_i$ zero. Let $k$ be such that $|c_k|=\max_i |c_i|$, then
$$\left|\nabla h(\phi_k(e_0))\right|\geq |c_k|\cdot|\nabla f(e_0)|-\sum_{i\neq k}|c_i|\cdot|\nabla f(\phi_i^{-1}\phi_k(e_0))| \geq |c_k|-\frac{1}{n+1} \sum _{i \neq k} |c_i|>0.$$
Hence $h$ is not constant and $\dim X \geq n+1$.
\end{proof}

\subsection{Lamplighters and products}\label{sec:product}

An interesting example of groups with no $c_0$ gradient harmonic functions are products of two infinite groups \cite[Corollary 4.14]{gournayProduct} (see \cite{gournayProduct} for other families of groups with no $c_0$ gradient harmonic functions, like groups with infinite center). Here we give an alternative proof that works for any two infinite \emph{graphs} (but will not give Gournay's result for any Cayley graph of a product, only for specific Cayley graphs).

\begin{theorem}\label{thm:product}For any two infinite connected graphs $G_1$, $G_2$, the lazy direct product $G_1\times G_2$ does not support any nontrivial harmonic function $h$ with $\nabla h\to 0$. If $G_1$ and $G_2$ are regular, the same holds for their Cartesian product.
\end{theorem}
The ``lazy direct product'' in the statement of the theorem relates to the usual direct product of lazy versions of $G_1$ and $G_2$, i.e.~add to $G_1$ and $G_2$ self loops so that there is some $c>0$ such that random walk has probability at least $c$ to stay where it is at any step. Even though adding laziness does not change the space of harmonic functions, adding laziness before taking direct product might change this space. In fact, if $G_1$ and $G_2$ are both bipartite then $G_1\times G_2$ is not even connected, while the direct product of their lazy versions is connected.

Recall that the direct product has $(g_1,g_2)\sim(h_1,h_2)\iff g_1\sim h_1,g_2\sim h_2$ while the Cartesian product has instead $(g_1=h_1\textrm{ and }g_2\sim h_2)\textrm{ or }(g_1\sim h_1\textrm{ and }g_2= h_2)$.
\begin{proof}
  We give the proof for the direct product, the proof for the Cartesian product is very similar. Let $R_i$ be random walk on $G_i$ and note that $(R_1,R_2)$ is random walk on $G_1\times G_2$ so $h(g_1,g_2)=\EE^{(g_1,g_2)}(h(R_1(t),R_2(t)))$ for all $t$. We first claim that this holds even if one walks only in one coordinate, namely
\begin{equation}\label{eq:one coord}
  h(g_1,g_2)=\EE^{g_1}(h(R_1(t),g_2))\qquad \forall t
\end{equation}
To see \eqref{eq:one coord} it will be convenient to let $X$ be a random variable with the same distribution as $(R_1(t),g_2)$. We now start two random walks, $S_1$ from $(g_1,g_2)$ and $S_2$ from $X$ and couple them so that they walk identically in the second coordinate, while in the first coordinate they walk with a constant time difference of $t$ (namely, the first step of $S_1$ is the first step used to construct $X$, the $t+1^{\textrm{st}}$ step of $S_1$ is the first step of $S_2$ etc). We get that $|S_1(s)-S_2(s)|\le t$ for all $s=0,1,\dotsc$, deterministically (here is where laziness was used). Fix some $\eps>0$ and let $\sigma$ be a stopping time when both $S_1$ and $S_2$ exit the (finite) set $U(t,\eps)\coloneqq\{v:\exists w\in B_t(v)\textrm{ s.t. }|\nabla h(w)|>\eps\}$. Then our coupling ensures that $|h(S_1(\sigma ))-h(S_2(\sigma))|\le t\eps$. Since $U$ is finite, $\sigma$ has a finite expectation and we can use the strong Markov property, which gives
\[
|h(g_1,g_2)-\EE(h(X))|=|\EE h(S_1(\sigma))-\EE h(S_2(\sigma))|
\le \EE |h(S_1(\sigma))- h(S_2(\sigma))|\le t\eps.
\]
Since $\eps$ was arbitrary, this shows \eqref{eq:one coord}.

The theorem now follows readily. Indeed, let $(g_1,g_2)$ and $(g_1,h_2)$ be two points in $G_1\times G_2$. Applying \eqref{eq:one coord} to both (with the same $R_1$) gives
\[
|h(g_1,g_2)-h(g_1,h_2)|=|\EE(h(R_1(t),g_2))-\EE(h(R_1(t),h_2))|
\le\EE|h(R_1(t),g_2)-h(R_1(t),h_2)|
\]
for any $t$. As $t\to\infty$, $R_1$ stays in $U(d(g_2,h_2),\eps)$ (same $U$ as in the previous paragraph) with probability tending to zero (and in this case the contribution to the expectation also tends to zero), while outside $U$ we have $|h(R_1(t),g_2)-h(R_1(t),h_2)|\le \eps d(g_2,h_2)$. Hence the right hand side tends to zero, and we get that $h$ does not depend on its second coordinate. The same argument gives that it does not depend on its first coordinate either, so it is constant.

The Cartesian product proof is very similar, because for regular graphs the random walk on the Cartesian product has both coordinates independent, after conditioning on how many steps were taken in each direction. This reproves \eqref{eq:one coord} using a very similar coupling, and the rest of the proof is identical.
\end{proof}
The proof above raises naturally the question whether the property of having a harmonic function with gradient going to zero is a quasi-isometry invariant for \emph{graphs}. This is not the case, we have a counterexample in the general spirit of the examples of \cite{L87,B91}. We will publish this example elsewhere.

\begin{theorem} \label{one-dimensional lamplighter}
There are no nonconstant harmonic functions with gradient in $c_0$ on $H\wr \mathbb{Z}$ (with the switch-or-move generators) for any finitely generated group $H$.
\end{theorem}

\begin{proof}
If the lamp group $H$ is finite, the result follows directly from Proposition \ref{sublinear} and the absence of sublinear harmonic functions on $H\wr \mathbb{Z}$ \cite{BDCKY}. Hence we will assume $H$ is infinite.

  Let $S$ be a set of generators for $H$, and consider the switch-or-move generator of $H\wr\ZZ$ with respect to $S$ and $\pm 1$. Let $h$ be a harmonic function on $H\wr \ZZ$ with $\nabla h\to 0$. Let $(q,0)\in H\wr \ZZ$ be fixed, and define a function $f:H\to\RR$ using
\[
f(g)=h(U(g),0)\qquad U(g)(n)=\begin{cases}
q(n) & n\ne 0,\\
g & n= 0.
\end{cases}
\]
Our goal is to show that $f$ is harmonic on $H$ (with respect to $S$). To see this fix some $g\in H$ and let $X$ be a random variable taking each of the neighbours of $g$ in $H$ with equal probability. Showing that $f$ is harmonic is equivalent to showing that $f(g)=\EE f(X)$.

Start two random walks $R_1$ and $R_2$ on $H\wr \ZZ$ starting from $(U(g),0)$ and $(U(X),0)$ respectively and couple them as follows. In the $\ZZ$ direction they walk together, so if we denote $R_i(t)=(\omega_i(t),n_i(t))$ then it is always the case that $n_1(t)=n_2(t)$ (and we drop the index and denote both by $n(t)$). When $n(t)\ne 0$ they also walk together in the $H$ direction so it is always the case that $\omega_1(k)=\omega_2(k)$ for all $k\ne 0$. Finally, when $n(t)=0$ they walk with a time shift of 1, namely the first time that both are at zero and decide to walk in the $H$ direction, $R_1$ does the step that was used to generate $X$ and $R_2$ does a new, independent step. The second time both are at zero and decide to walk in the $H$ direction, $R_1$ does the step that $R_2$ did in the previous time, and $R_2$ does a new, independent step. Thus it is always the case that $d(\omega_1(0),\omega_2(0))\le 1$.

Fix two large parameters $N$ and $R$ and define next the stopping time $T=\min\{ t>N \, : \, n_t\in\{-R,0,R\}\}$. It is well known and easy to see that $\EE[T]<\infty$ (in fact, $T$ has an exponentially decreasing tail). Now, $h(R_i)$ is a martingale. It has bounded increments since $\nabla  h$ is bounded. Therefore we can use Doob's optional stopping theorem, and deduce that
\begin{align*}
f(g)- \EE f(X)&=\EE(h(R_1(T))-h(R_2(T)))\\
&=\EE((h(R_1(T))-h(R_2(T)))\cdot \mathbbm{1}\{n(T)\in\{\pm R\}\}) \\
& \,+ \EE((h(R_1(T))-h(R_2(T)))\cdot \mathbbm{1}\{n(T)=0\}) = I+II.
\end{align*}
Under the event $n(T)\in \{\pm R\}$ we have $d(R_1(T),R_2(T))\le 2R+1$, and there is a path of length $\leq 2R+3$ between $R_1(T)$ and $R_2(T)$ that never enters $B_R(\textrm{id})$, the open ball in $H\wr\ZZ$ (simply light the lamp at $\pm R$, move to $0$ and fix the lamp there then come back and fix back the lamp at $\pm R$). Since $h$ has $c_0$-gradient, we conclude that under $\{n(T)=\pm R\}$ we have $h(R_1(T))-h(R_2(T)) = o(R)$. Since for any $N$ we have $\PP(n(T)=\pm R)\le \frac{C_N}{R}$, we conclude that $I\to 0$ as $R\to\infty$ for every $N$.

It remains to deal with the event $n(T)=0$. In this case $R_1(T)$ and $R_2(T)$ are neighbours. For any fixed $r$, $\PP(R_1(T) \in B_r(\textrm{id}))\rightarrow 0$ as $N\rightarrow \infty$. Since $\nabla h\to 0$ this implies that $II \rightarrow 0$ uniformly in $R>N$ as $N\rightarrow \infty$. Combining the estimates for $I$ and $II$ gives that $f(g)=\EE(f(X))$, as needed.

Recall that in the beginning of the proof we fixed some $q$. With the same $q$, define
\[
f_2(g_0,g_1)=h(U_2(g_0,g_1),0)\qquad U_2(g_0,g_1)=\begin{cases}
q(n) & n\not\in\{0,1\},\\
g_n & n\in\{0,1\}.
\end{cases}
\]
By what we just proved (and translation invariance), $f_2$ is harmonic in both its parameters. This is stronger than being harmonic in the lazy direct product $H\times H$. And, of course, $\nabla f_2\to 0$ as $(g_0,g_1)\to\infty$. Applying Theorem \ref{thm:product} we get that $f_2$ is constant. Thus $h$ depends on neither its $0^{\textrm{th}}$ nor its $1^{\textrm{st}}$ coordinates. By translation invariance, $h$ does not depend on any of its coordinates. Thus, it is a harmonic function on $\ZZ$ with $\nabla h\to 0$. We conclude that $h$ is constant.
\end{proof}

\section{The five-dimensional lamplighter}

\begin{theorem}\label{lamplighter}
The Cayley graph of $\mathbb{Z}_2\wr\mathbb{Z}^5$ with the switch-move-switch generators has a nonconstant bounded harmonic function with gradient in $c_0$.
\end{theorem}
(The switch-move-switch generators are with respect to $\ZZ_2$ and the standard generators of $\ZZ^5$).

Let $X_n=(\omega_n,\uu{v}_n)$ be a random walk on $\mathbb{Z}_2\wr\mathbb{Z}^5$, starting from $g=(\omega_0,\uu{v}_0)$. We call $\uu{v}_0$ the initial lamplighter position and $\omega_0$ the initial lamp configuration. 
We denote by $\omega$ the asymptotic lamp configuration on $\ZZ^5$ (i.e. $\omega(\uu{y}):=\lim_{n\rightarrow \infty} \omega_n(\uu{y})$) which exists a.s.~since $\ZZ^5$ is transient. (We remark that by the results of \cite{E11}, the asymptotic lamp configurations can be identified with the Poisson boundary of our group, but we will not use this fact). Then $\omega=\omega_0+ \omega_\oplus$, where $\omega_\oplus$ are the lamps that are changed asymptotically by the walker. We denote by $\gamma=\gamma((X_n)_{n\geq 0)}$ the projection of the random walk to $\ZZ^5$, and by $\gamma_{[T_1,T_2]}$ the projection of $X_{T_1},X_{T_1+1},\ldots,X_{T_2}$ to $\ZZ^5$.   
We denote by $\EE^g$ the expectation with respect to the random walk started at $g\in \ZZ_2\wr\ZZ^5$.\\
We start with some simple lemmas regarding random walks on $\mathbb{Z}_2\wr\mathbb{Z}^5$. 


\begin{lem}\label{lem1}
For any $s>0$ we have
$\PP(\omega\cap (B_s(\uu{v}_0)\setminus \{\uu{v}_0\}) =\emptyset) \leq 2^{1-s}.$
\end{lem}
\begin{proof}
Let $m=\lceil s\rceil-1$ and $\uu{y}_0=\uu{v}_0$ and for $i=1, \dots, m$ let $\uu{y}_i$ be the first point in $B_s(\uu{v}_0)$ that the random walk visits and that does not coincide with  $\uu{y}_0, \dots, \uu{y}_{i-1}.$ Note that the events 
$$A_{j_1, \dots, j_m}=\{\omega(\uu{y}_1)=j_1, \dots, \omega(\uu{y}_m)=j_m\}$$
have equal probabilities since there are measure-preserving bijections between them that change only the first switch of the last step starting at $\uu{y}_i$, $i=1, \dots, m$. Hence, $\PP(A_{j_1, \dots, j_m})=\frac{1}{2^m}$. Now we have
\begin{equation*}
    \PP(\omega \cap (B_s(\uu{v}_0)\setminus \{\uu{v}_0\})=\emptyset) \leq \PP(\omega(\uu{y}_1)= \dots =\omega(\uu{y}_m)=0)=\frac{1}{2^m}\le 2^{1-s}.\qedhere
\end{equation*}
\end{proof}

\begin{cor}\label{cor:Bs gamma}
If $\gamma$ is the path of the projection of our random walk to $\ZZ^5$ then
$$\PP(\uu{x}\in\gamma, \omega \cap B_s(\uu{x})=\emptyset) \leq \frac{1}{2^s}.$$
\end{cor}
\begin{proof}
This follows by the same argument as the previous lemma, counting $\uu{x}$ as well, when one considers a random walk that starts at $X_T=(\omega_0', \uu{x})$, where $T$ is the first hitting time of $\uu{x}$ and $\omega_0'$ are the lamps that are lit on at the time $T$.
\end{proof}
\begin{lem}\label{expectation1}
For some $C_1, C_2>0$ (which depend on the starting point) and any $r\ge 1$ we have
    $C_1r^2 \le\EE(|\omega_{\oplus} \cap B_r(\uu{0})|) \le C_2r^2.$
\end{lem}
\begin{proof} Indeed,
$$\EE\left(|\omega_{\oplus} \cap B_r(\uu{0})|\right)=\sum_{\uu{x}\in B_r(\uu{0})}\EE(\omega_{\oplus}(\uu{x})).$$
The hitting probability estimates of $\mathbb{Z}^5$ give us that$$
\frac{C_1}{(1+|\uu{x}-\uu{v}_0|)^3}
\le \EE(\omega_{\oplus}(\uu{x}))
= \frac12\PP^{\uu{v}_0}(\textrm{RW visits } \uu{x})
\le \frac{C_2}{(1+|\uu{x}-\uu{v}_0|)^3}.
$$
Summing over $\uu{x}\in B_r(\uu{0})$ gives us the required inequalities. 
\end{proof}
\begin{note*}
Note that there exists an absolute constant $C_2'$ such that the upper bound holds with $C_2'$ for any starting point.
\end{note*}
Let us introduce some more notation.
Let $A(r_1,r_2):=B_{r_1}(\uu{0})\setminus B_{r_2}(\uu{0})$. Here we put $A(r_1,r_2):=B_{r_1}(\uu{0})$ if $r_2\leq 0.$ Given a set  $A\subset \ZZ^5$ and a lamp configuration $\omega\in \bigoplus_{\uu{z} \in \ZZ^5}\mathbb{Z}_2$ define an $M$-path from $x$ to $y$ in $A$ to be a sequence $\uu{x}=\uu{x}_0,\dotsc,\uu{x}_n=\uu{y} $ such that $\omega(\uu{x}_i)=1, \uu{x}_i\in A,|\uu{x}_i - \uu{x}_{i+1}|\le M $. We also denote $|\omega \cap A|:= \#\{\uu{z}\in A: \omega(\uu{z})=1\}$ .
We are now ready to define our function. Let
\phantomsection\label{pg:defll}
\begin{align}
\mathcal{N}(\omega)&=\inf_{r\geq 2} \varphi_{\omega}(r), \textrm{ where } \varphi_{\omega}(r)=\min\left(1, \frac{r^2\ln^3(r)}{|\omega \cap B_r(\uu{0})|} \right),\nonumber\\
\mathcal{C}(\omega)&=\max\Big(1,\sup_{r\geq 3} \frac{\psi_\omega(r)}{\ln^2r}\Big),\textrm{ where }\nonumber\\
\psi_{\omega}(r)&=\min\{\kappa\in\ZZ_{\ge0}:  \forall \uu{x},\uu{y} \in \omega \cap A(2r-\kappa,r+\kappa) \, \exists \kappa \text{-path from $\uu{x}$ to $\uu{y}$ in }\nonumber\\ 
&\hphantom{=\min\{\kappa\in\ZZ_{\ge0}:\;}A(r^2+\kappa,\sqrt{r}-\kappa)\}.\label{eq:def psi}
\end{align}

The letter $\mathcal{C}$ stands for \emph{connectivity} --- this is the term that makes $h$ small in configurations that are not connected (the reader might want to recall the proof sketch in \S\ref{sec:asketch}). We remark that the $\kappa$ in the annuli in (\ref{eq:def psi}) are there only to simplify some technical issues in the proof. The reader can safely think about (\ref{eq:def psi}) as if it says ``$\forall\uu{x},\uu{y}\in\omega\cap A(2r,r) \;\exists\kappa$-path from $\uu{x}$ to $\uu{y}$ in $A(r^2,\sqrt{r})$''.
\begin{note}\label{rem:psi less 4r}
  Note that if $\kappa\ge\frac12r$ then the annulus $A(2r-\kappa,r+\kappa)$ is empty, there are no such $\uu{x}$ and $\uu{y}$ and the condition holds trivially. Thus it is always the case that $\psi_\omega(r)\le \lceil r/2\rceil$. 
  It follows that $\psi_{\omega}(r)$ is defined by the set $\omega \cap B_{r^2+r}(\uu{0}).$
\end{note}
We may finally define our function
$$f(g)=\EE^g\left( \omega(\uu{0})\cdot \frac{\mathcal{N}(\omega)}{\mathcal{C}(\omega)}\right).$$
(we consider here $\omega(\uu{0})$ as 0 or 1).

Let us begin the proof of Theorem \ref{lamplighter} by sketching our argument. 
We need to show that $f$ is a nonconstant bounded harmonic function with gradient in $c_0$. The fact that $f$ is harmonic follows simply from it being an expectation over a tail-measurable function. $f$ is clearly bounded as all three terms $\omega(\uu{0}), \mathcal{N}(\omega)$ and $\frac{1}{\mathcal{C}(\omega)}$ are bounded by $1$.
We first turn to proving that $\nabla f\in c_0$, which is where the bulk of the work lies. Note that if a point  $g=(\omega_0, \uu{v}_0)$ is far away then either the lamplighter must be far away, or there must be some far away lamp that is on. 
In the first case, we show that the gradients are small by showing that w.h.p. $\mathcal{C}(\omega)$ and $\mathcal{N}(\omega)$ do not change by much when making a single random walk step. This is done using a coupling argument in Lemma \ref{lem:lighter far}. 
To deal with the case where the lamplighter is close to the origin but there is some far away lamp in $\omega_0$, we note that either there is some large $r$ such that there are lots of lamps at scale $r$, (that is $|\omega_0\cap A(2r,r)|>r^{2.5}$, though the exact condition is somewhat more complicated), or for all large $r$ only ``few'' lamps are on, e.g. $|\omega_0 \cap A(2r,r)| \leq r^{2.5}$. 
In the first case, we will argue that $\varphi_\omega(r)$ is small (w.h.p.) and therefore $\mathcal{N}(\omega)$ is small. This is done in Lemma \ref{subcase1}. In the second case, we consider some large $r$ at which there is a lamp in $\omega_0 \cap A(2r,r)$ and we argue that the path of the random walk will miss $\omega_0 \cap A(2r,r)$  by a large margin w.h.p. Since the random walk will (w.h.p.) light up at least one lamp along its path, the corresponding lamp configuration  $\omega \cap A(2r,r)$ will be very poorly connected. This will mean that $\psi(r)$ is large and so is $\mathcal{C}(\omega)$. This is done in Lemma \ref{subcase2}. The two cases are tied together in Lemma \ref{lem:conf far}, showing that $f$ is small, implying that $\nabla f$ is small as well.\\
At last it will remain to show that $f$ is nonconstant. This is done in Lemma \ref{le:not const} and the discussion around it, by showing that for a typical random walk, $\mathcal{N}(\omega)$ is not too small and $\mathcal{C}(\omega)$ is not too big. 

Let us start the full proof. 

\begin{lem}\label{lem:lighter far}
We have $|(\nabla f)(\omega_0,\uu{v}_0)|\le C/\ln|\uu{v}_0|$ for any element $(\omega_0,\uu{v}_0)$ with $|\uu{v}_0|$ large enough. 
\end{lem}
\begin{proof} Recall the notation $\omega=\omega_0+\omega_\oplus$, where $\omega_0$ is the initial configuration, $\omega_\oplus$ are the lamps changed by the walk and $\omega$ is the configuration at time $\infty$. 
Let $\omega'$ be the asymptotic lamp configuration that one gets when the walker starts from a neighbour of $(\omega_0,v_0)$ and makes the same moves. One can write $\omega'$ as $\omega_0+\omega_{\oplus}'$, where $\omega_{\oplus}'$ differs from $\omega_{\oplus}$ either by the shift by the generator $e_i$ and possibly also by the value at $v_0$ and one of its neighbours. Since $\PP^{\uu{v}_0}(\textrm{hit }\uu{0}) \approx |\uu{v}_0|^{-3}$ with high probability we have $\omega(\uu{0})=\omega'(\uu{0})=\omega_0(\uu{0}).$ Note that $\omega(\uu{0})$, $\mathcal{N}(\omega)$ and $\nicefrac{1}{\mathcal{C}(\omega)}$ are all less than or equal to 1, so it is enough to get estimates for $|\mathcal{N}(\omega)-\mathcal{N}(\omega')|$ and for $|\nicefrac{1}{\mathcal{C}(\omega)}-\nicefrac{1}{\mathcal{C}(\omega')}|$ that hold with high probability. We start with estimating $|\mathcal{N}(\omega)-\mathcal{N}(\omega')|$. First, if $r<\sqrt{|\uu{v}_0|}$ then
\begin{align}
\PP\left( \exists r < \sqrt{|\uu{v}_0|}: \varphi_{\omega}(r) \neq \varphi_{\omega'}(r) \right) 
&\le \PP\left( \exists r < \sqrt{|\uu{v}_0|}: \omega \cap B_r(\uu{0}) \neq \omega' \cap B_r(\uu{0}) \right) \nonumber\\
&\le \PP\left( \gamma \cap B_{\sqrt{|\uu{v}_0|}+1}(\uu{0}) \neq \emptyset\right)
 \le C|\uu{v}_0|^{-3/2}. \label{eq:025}
\end{align}
(Recall that $\gamma$ is the projection of our random walk on $\ZZ^5$). Let us now consider the case when $r \ge \sqrt{|\uu{v}_0|}$.
\begin{lem} \label{lem_intheball}
      $\PP\left(\exists r \ge \sqrt{|\uu{v}_0|}: |\omega_{\oplus} \cap B_r(\uu{0})| \ge r^2\ln^2(r)\right) \le \frac{C}{\ln(|\uu{v}_0|)}.$
\end{lem}
\begin{proof}
If for $r \in [2^k\sqrt{|\uu{v}_0|}, 2^{k+1}\sqrt{|\uu{v}_0|})$ we have $|\omega_{\oplus} \cap B_r(\uu{0})| \ge r^2\ln^2(r)$, then for $r_k=2^{k+1}\sqrt{|\uu{v}_0|}$ we have
$$|\omega_{\oplus} \cap B_{r_k}(\uu{0})| \ge \frac{r_k^2}{4}\ln^2\left(\frac{r_k}{2}\right).$$
Now 
\begin{align*}
\PP\left(\exists r \ge \sqrt{|\uu{v}_0|}: |\omega_{\oplus} \cap B_r(\uu{0})| \ge r^2\ln^2(r)\right) 
&\le \sum \limits_{k=0}^{\infty}\PP\left( |\omega_{\oplus} \cap B_{r_k}(\uu{0})| \ge \frac{r_k^2}{4}\ln^2\left(\frac{r_k}{2}\right) \right) \\
&\stackrel{(*)}{\le} \sum \limits_{k=0}^{\infty} \frac{C}{\left(k+\frac{\ln(|\uu{v}_0|)}{2\ln(2)}\right)^2}\approx \frac{C}{\ln(|\uu{v}_0|)}.
\end{align*}
Where $(*)$ follows from Lemma \ref{expectation1} and Markov's inequality. This finishes the proof. 
\end{proof}
Returning to the proof of Lemma \ref{lem:lighter far}, 
we have $||\omega \cap B_r(\uu{0})|-|\omega'\cap B_r(\uu{0})|| \le 2|\omega_{\oplus} \cap B_{r+1}(\uu{0})|+2$. Without loss of generality we can assume that $|\omega \cap B_r(\uu{0})| \ge |\omega' \cap B_r(\uu{0})|$. If $|\omega \cap B_r(\uu{0})| \le r^2\ln^3(r)$ then $\varphi_{\omega}(r)=\varphi_{\omega'}(r)=1$. Otherwise, 
\begin{align}|\varphi_{\omega}(r)-\varphi_{\omega'}(r)| 
&\leq \frac{r^2\ln^3(r)}{|\omega \cap B_r(\uu{0})|}\cdot \frac{\left(|\omega \cap B_r(0)|-|\omega' \cap B_r(\uu{0})|\right)}{|\omega' \cap B_r(\uu{0})|} \nonumber\\
&\le \frac{2|\omega_{\oplus} \cap B_{r+1}(\uu{0})|+2}{r^2\ln^3(r)-(2|\omega_{\oplus} \cap B_{r+1}(\uu{0})|+2)}.\label{eq:05}
\end{align}
Thus, we can estimate
\begin{align*}
    \lefteqn{\PP\left( \exists r \ge \sqrt{|\uu{v}_0|}: |\varphi_{\omega}(r)-\varphi_{\omega'}(r)|\ge \frac{C}{\ln(|\uu{v}_0|)}\right)}\qquad&\\
&\le\PP\left( \exists r \ge \sqrt{|\uu{v}_0|}: |\varphi_{\omega}(r)-\varphi_{\omega'}(r)|\ge 
\frac{2r^2\ln^2(r)+2}{r^2\ln^3(r)-2r^2\ln^2(r)-2}\right) \\
&\stackrel{\textrm{(\ref{eq:05})}}{\le} \PP\left( \exists r \ge \sqrt{|\uu{v}_0|}: |\omega_{\oplus} \cap B_{r+1}(\uu{0})| \ge r^2\ln^2(r)\right) \le \frac{C}{\ln(|\uu{v}_0|)},
\end{align*}
where in the last inequality we used Lemma \ref{lem_intheball}.
Putting together the cases of $r<\sqrt{|\uu{v}_0|}$ (\ref{eq:025}) and $r\ge\sqrt{|\uu{v}_0|}$ gives us that 
$$\PP\left(|\mathcal{N}(\omega)-\mathcal{N}(\omega')|< \frac{C}{\ln(|\uu{v}_0|)}\right) \ge 1-\frac{C}{\ln(|\uu{v}_0|)}.$$
\medskip

\noindent\textbf{Step 2.}
We now move to estimating $|\nicefrac{1}{\mathcal{C}(\omega)}-\nicefrac{1}{\mathcal{C}(\omega')}|$. First, if $r < \sqrt[4]{|\uu{v}_0|},$ we have
\begin{equation}\label{eq:small r}
\PP\bigg( \exists r < \sqrt[4]{|\uu{v}_0|}: \psi_{\omega}(r) \neq \psi_{\omega'}(r) \bigg) \le  \PP\left( \gamma \cap B_{C\sqrt{|\uu{v}_0|}}(0)\neq \emptyset\right)\le C|\uu{v}_0|^{-\frac{3}{2}}.
\end{equation}
(In the first inequality we used that $\psi(r)$ is defined by $B_{r^2+r}(\uu{0})$, see Remark \ref{rem:psi less 4r}. The second inequality is a standard hitting probability for balls in $\ZZ^d$, see e.g.~\cite[Proposition 6.4.2]{lawler2010random}).


Let us fix some $r\ge \sqrt[4]{|\uu{v}_0|}$. 
Let $S=\lceil20\ln(r)\rceil$, let $T_1$ be the first time when the random walk is outside $B_{r-S-1}(\uu{0})$ and let $T_2$ be the last time when the random walk is inside $B_{2r+S+1}(\uu{0})$. Let $\mathcal{G}=\mathcal{G}_r$ be the event that
$\gamma([T_1,T_2])\subset A(r^2, \sqrt{r})$ and that for every $x\in \gamma\cap B_{r^2+r}(\uu{0})$ we have that $\omega \cap B_{S}(x) \neq \emptyset$ and $\omega' \cap B_{S}(x) \neq \emptyset$. 
Recall the function $\psi_\omega$ used to define $\mathcal{C}$, \eqref{eq:def psi}.
\begin{lem}Under $\mathcal{G}$ we have that  $\psi_\omega(r)\le \psi_{\omega'}(r)+ 2S+2$, and the same with $\omega$ and $\omega'$ exchanged.
\end{lem}
\begin{proof}The proofs for $\omega$ and $\omega'$ are identical, so let us do the $\omega$ case for concreteness. We may assume that $r$ is sufficiently large. 
  We first claim that under $\mathcal{G}$, for every $\uu{z}\in \omega\cap B_{r^2+r-1}(0)$ there exists a $\uu{z}'\in\omega'\cap B_{S+1}(\uu{z})$ and vice versa. Indeed, if $d(\uu{z},\gamma)>1$ then $\uu{z}\in \omega\implies \uu{z}\in\omega'$ and we may simply take $\uu{z}'=\uu{z}$. Otherwise, we take $\uu{u}\in\gamma$ with $d(\uu{z},\uu{u})\le 1$ and use the definition of $\mathcal{G}$ to find a $\uu{z}'\in \omega'\cap B_S(\uu{u})$.

  Let now $\kappa\ge 0$ and let $\uu{x},\uu{y}\in \omega\cap A(2r-\kappa,r+\kappa)$. We use the fact just established to find $\uu{x}',\uu{y}'\in \omega'$ with $|\uu{x}-\uu{x}'|\le S+1$,
$|\uu{y}-\uu{y}'|\le S+1$. In particular, $\uu{x}',\uu{y}'\in A(2r-\kappa+S+1,r+\kappa-S-1)$. If it is the case that $\kappa-S-1\ge \psi_{\omega'}(r)$ then we may find a $(\kappa-S-1)$-path in $\omega'\cap A(r^2+\kappa-S-1,\sqrt{r}-\kappa+S+1)$ between $\uu{x}'$ and $\uu{y'}$. Let that path be $\uu{x}'=\uu{z}_1',\uu{z}_2',\dotsc,\uu{z}_n'=\uu{y}'$. We use the fact from the previous paragraph in the opposite direction and find a $z_i \in \omega\cap B_{S+1}(\uu{z}_i')$ for every $i$. The path $\uu{x},\uu{z}_1,\dotsc,\uu{z}_n,\uu{y}$ is a $(\kappa+S+1)$-path in $\omega\cap A(r^2+\kappa+S+1,\sqrt{r}-\kappa-S-1)$ between $\uu{x}$ and $\uu{y}$. Using this with the minimal $\kappa$ allowed, namely $\psi_{\omega'}(r)+S+1$ we see that we constructed a  $(\psi_{\omega'}+2S+2)$-path between $\uu{x}$ and $\uu{y}$. Since $\uu{x}$ and $\uu{y}$ were arbitrary elements in $A(2r-\psi_{\omega'}(r)-S-1,r+\psi_{\omega'}(r)+S+1)$, which is larger than the annulus we need to examine, we see that $\psi_\omega(r)\le \psi_{\omega'}(r)+2S+2$, as needed.
\end{proof}
We conclude that, still under $\mathcal{G}_r$,
$$\min\Big(1,\frac{\ln^2 r}{\psi_\omega(r)}\Big)\ge \Big(1-\frac{C}{\ln r}\Big)\inf_{s}\min\Big(1,\frac{\ln^2 s}{\psi_{\omega'}(s)}\Big)
$$
and if $\mathcal{G}_r$ holds for all $r\ge \sqrt[4]{|\uu{v}_0|}$ and in addition $\psi_\omega(r)=\psi_{\omega'}(r)$ for all $r<\sqrt[4]{|\uu{v}_0|}$ then
\begin{equation}\label{eq:inf ome omep}
\min\Big(1,\inf_{r}\frac{\ln^2 r}{\psi_{\omega}(r)}\Big)\ge \Big(1-\frac{C}{\ln|\uu{v}_0|}\Big)\inf_{r}\min\Big(1,\frac{\ln^2 r}{\psi_{\omega'}(r)}\Big).
\end{equation}
The same holds with $\omega$ and $\omega'$ exchanged.

As for the probability of $\mathcal{G}_r$, we write
\begin{equation}\label{eq:prob Gr}
  \PP \left(\textrm{not }\mathcal{G}_r\right)\le |B_{r^2+2r}(\uu{0})|\cdot 2\cdot \left(\frac{1}{2}\right)^{20\ln(r)-1}+Cr^{-3/2}\le Cr^{-3/2},
\end{equation}
where the estimate of first term used Lemma \ref{lem1}. We also used here the fact that $10-20\ln(2)\le -\frac{3}{2}$.

Putting everything together gives
\begin{align*}\PP\left( \left|\frac{1}{\mathcal{C}(\omega)}-\frac{1}{\mathcal{C}(\omega')}\right| > \frac{C}{\ln|\uu{v}_0|}\right)
&\stackrel{(*)}{\le} \PP \left( \exists r< \sqrt[4]{|\uu{v}_0|}:\psi_{\omega}(r)\ne\psi_{\omega'}(r)\right)+\sum_{r>\sqrt[4]{|\uu{v}_0|}}\PP(\textrm{not } \mathcal{G}_r)\\
&\stackrel{\mathclap{(**)}}{\le} C|\uu{v}_0|^{-3/2}+\sum \limits_{r\ge \sqrt[4]{|\uu{v}_0|}}Cr^{-3/2}\le C|\uu{v}_0|^{-1/8}.
\end{align*}
where $(*)$ follows by using \eqref{eq:inf ome omep} both as is and with $\omega$ and $\omega'$ exchanged, while $(**)$ follows from \eqref{eq:small r} and \eqref{eq:prob Gr}. This finishes the proof of Lemma \ref{lem:lighter far}.
\end{proof}

We next turn to deal with the case where the lamplighter is close to the origin but there is some far away lamp in $\omega_0$. 
\begin{lem}\label{lem:conf far}
Let $s_0=\frac{2}{3}\max\{|\uu{v}|: \omega_0(\uu{v})=1\}$, and assume $|\uu{v}_0|\le \frac18 \sqrt{s_0}$. Then 
$$|f(\omega_0,\uu{v}_0)|\le\frac C{\ln|s_0|}.$$
\end{lem}
Notice that in this case we prove that $f$ itself is small.
We only need, of course, that $\nabla f$ is small, but that follows from the fact that $f$ is small. 
\begin{proof}
We may assume without loss of generality that $s_0$ is sufficiently large. We divide into two subcases covered by Lemma~\ref{subcase1} and Lemma~\ref{subcase2} respectively:
\begin{enumerate}
\item for some $s\in \left[\frac14\sqrt{s_0}, s_0\right]$ we have $|\omega_0\cap A(2s,s)|>s^{2.5}$. 
\item for all $s\in \left[\frac14\sqrt{s_0}, s_0\right]$ we have $|\omega_0\cap A(2s,s)|\le s^{2.5}$.
\end{enumerate}

\begin{lem}
\label{subcase1}
Assume that $|\omega_0\cap A(2s,s)|>s^{2.5}$ for some $s$. Then  
$$\PP\left(\mathcal{N}(\omega) \geq \frac{8\ln^3(2s)}{\sqrt{s}}\right)\leq \frac{C}{\sqrt{s}}.$$
\end{lem}
\begin{proof}
Indeed,
\begin{align*}
\lefteqn{\PP\left(\mathcal{N}(\omega) \geq \frac{8s^2\ln^3(2s)}{s^{2.5}}\right)
\leq \PP\left(\frac{4s^2\ln^3(2s)}{|\omega\cap B_{2s}(\uu{0})|}\geq \frac{8s^2\ln^3(2s)}{s^{2.5}} \right)}\qquad&\\
&=\PP \left(|\omega\cap B_{2s}(\uu{0})| \leq \tfrac12 s^{2.5}\right)\leq \PP\left(|\omega_{\oplus} \cap B_{2s}(\uu{0})| \geq \tfrac12 s^{2.5}\right) \leq \\
&\leq \frac{4s^2C}{s^{2.5}}=\frac{C'}{\sqrt{s}},
\end{align*}
where the last inequality is just Markov's inequality.
\end{proof}
\begin{lem}
\label{subcase2}
Assume that for all $s\in \left[\frac14\sqrt{s_0}, s_0\right]$ we have $|\omega_0 \cap A(2s,s)| \leq s^{2.5}$. Then 
$$\PP\left(\frac{1}{\mathcal{C}(\omega)}> \frac{1}{\ln(s_0)}\right)\le C\cdot s_0^{-1/5}.$$
\end{lem}
\begin{proof}

  By the definition of $s_0$, there exists an $\uu{x}\in \omega_0\cap A(2s_0-\ln^3 s_0,s_0+\ln^3 s_0)$. Let $\mathcal{H}$ be the event that $d(\gamma, \omega_0\cap A(s_0^2+\ln^3 s_0,\sqrt{s_0}-\ln^3 s_0))>\ln^3 s_0$ (here and in the rest of the proof, $d$ refers to the Euclidean distance on $\RR^2$) and that $\omega\cap\gamma\cap A(2s_0-\ln^3 s_0,s_0+\ln^3 s_0)\ne\emptyset$. Under $\mathcal H$, the second condition gives a $\uu{y}\in\omega\cap A(2s_0-\ln^3 s_0,s_0+\ln^3 s_0)$ while the first condition ensures that $\uu{x}$ is also in $\omega$ and that there is no $(\ln^3 s_0)$-path between $\uu{x}$ and $\uu{y}$ inside $\omega \cap A(s_0^2+\ln^3(s_0), \sqrt{s_0}-\ln^3(s_0))$. Thus $\psi_\omega(s_0)\ge\ln^3 s_0$.

By the definition of $\mathcal{C}(\omega)$ we have \begin{equation}
    \PP\left(\frac{1}{\mathcal{C}(\omega)}> \frac{1}{\ln(s_0)}\right) \le \PP (\psi_{\omega}(s_0)<\ln^3(s_0)) \le \PP(\text{not }\mathcal{H}),
\end{equation}
so it remains to estimate $\PP(\text{not } \mathcal{H})$. To this end we introduce the sets $A_k$ that are Euclidean $(\ln^3 s_0)$-neighbourhoods of $\omega_0\cap A(s_0\cdot2^{1-k},s_0\cdot 2^{-k})$, where $k$ goes from $0$ to $K=\lfloor\log_2\sqrt{s_0}\rfloor+2$ (we need not consider negative $k$ since for them $A_k=\emptyset$, as we defined $s_0$ as the bound for $\omega_0$). 
Using the hitting estimates of $\ZZ^5$ gives
\begin{align*}
\PP(\text{not }\mathcal{H})
&\le \PP (\omega_{\oplus} \cap A(2s_0-\ln^3 s_0,s_0+\ln^3 s_0) =\emptyset)+\sum_{k=0}^K \PP(\gamma\cap A_k\ne\emptyset)\\
&\le \left(\frac{1}{2}\right)^{s_0-2\ln^3 s_0}+ \sum_{k=0}^K C(\ln s_0)^{15}\cdot (s_0\cdot 2^{-k})^{2.5}\cdot \frac{C}{(s_0\cdot 2^{-k}-\ln^3(s_0)-|\uu{v}_0|)^3}. 
\end{align*}
Since $|\uu{v}_0|\le\frac18 \sqrt{s_0}$ and $s_0\cdot2^{-k}\ge \frac14\sqrt{s_0}$ by construction, we have $s_0\cdot 2^{-k}-\ln^3(s_0)-|\uu{v}_0|\ge C\cdot s_0\cdot 2^{-k}$ for sufficiently large $s_0$. So the last term above can be estimated by $C\ln^{15}(s_0)\sum(s_02^{-k})^{-1/2}\le C\ln^{15}(s_0)\cdot s_0^{-1/4}\le Cs_0^{-1/5}$. 
\end{proof}
We see that in both subcases $\omega(0)\cdot \frac{\mathcal{N}(\omega)}{\mathcal{C}(\omega)}$ is small with high probability, that means that $f(\omega_0,\uu{v}_0)$ is small. This completes the proof of Lemma \ref{lem:conf far}.
\end{proof}
To prove that $f$ is nonconstant it is sufficient to show that $f(0,\uu{0})>0$, since $f\ge 0$ and we already showed in Lemma~\ref{lem:conf far} that $f(\mathbbm{1}_{n e_1},\uu{0}) \to 0$ when $n \to \infty$. First, note that $\PP^{(0,\uu{0})}(\omega(\uu{0})=1)=\frac{1}{2}$. Since all factors inside the expectation in the definition of $f$ are nonnegative, the proof of the fact that $f(0,\uu{0})>0$ can be reduced to the following lemma. 
\begin{lem}\label{le:not const}
    We have $\PP^{(0,\uu{0})}(\mathcal{N}(\omega)>0)=1$ and $\PP^{(0,\uu{0})}(\mathcal{C}(\omega)<\infty)=1$.
\end{lem}
\begin{proof}
    We start with the first part. Note that $\varphi_\omega(r)\ge c_0r^{-3}$ for some $c_0$. For any $k_0$ we can estimate 
    \begin{align*}
        \PP^{(0,\uu{0})}\left(\mathcal{N}(\omega)<c_0\cdot 2^{-3k_0}\right)\le \PP\left(\exists~ r\ge 2^{k_0}: |\omega\cap B_r(\uu{0})|\ge c_0 \cdot 2^{3k_0}\cdot r^2\ln^3(r)\right)\\
        \le \sum_{k=k_0+1}^{\infty} \PP\left(|\omega\cap B_{2^k}(\uu{0})|\ge c\cdot 2^{2k+3k_0}\cdot k^3\right)\le C\sum_{k=k_0+1}^{\infty} \frac{2^{2k}}{k^3\cdot 2^{2k+3k_0}} \le C\cdot 2^{-3k_0}.
    \end{align*}
    Here we used Lemma~\ref{expectation1}, Markov's inequality and the fact that if $|\omega\cap B_r(\uu{0})|$ is large and $2^{k-1}\le r<2^{k}$ then $|\omega\cap B_{2^k}(\uu{0})|$ is also large. 

    To prove the second part recall that $\psi_\omega(r)\le 4r$. We will write a bound similar to the one given at the end of the proof of Lemma~\ref{lem:lighter far}. Let $T_r$ be the first time when the random walk is outside $B_r(\uu{0})$ and let $T'_r$ be the last time when the random walk is inside $B_{2r}(\uu{0})$. Let $\mathcal{L}_r$ be the event that $\gamma_{[T_r,T'_r]}\subseteq A(r^2,\sqrt{r})$ and that for every $\uu{x}\in\gamma\cap B_{r^2}(\uu{0})$ we have $\omega\cap B_{r_0\ln^2(r)}(\uu{x})\ne\emptyset$.  We note that the first part of $\mathcal{L}_r$ has probability at least $1-Cr^{-3/2}$ \cite[Proposition 6.4.2]{lawler2010random} while the second has probability at least $1-C\exp(-c\ln^2 r)$, from Corollary \ref{cor:Bs gamma}. Thus, for large enough $r_0$ we have
    \begin{align*}
        \PP^{(0,\uu{0})}(\mathcal{C}(\omega)>4r_0)\le \sum_{r=r_0}^{\infty} \PP(\psi_\omega(r)\ge 4r_0\ln^2(r))\le \sum_{r=r_0}^{\infty} \PP(\text{not}~ \mathcal{L}_r)\le C\sum_{r=r_0}^{\infty} r^{-\frac{3}{2}}\le C r_0^{-\frac{1}{2}},
    \end{align*}
    as needed.
\end{proof}
So we proved that the constructed harmonic function $f$ is nonconstant and has gradient in $c_0$. This terminates the proof of Theorem \ref{lamplighter}.

\section{The Liouville example}
\label{sec:Liouville}

\subsection{Constructing the group}
Let $Q$ be an infinitely generated 2-step nilpotent group, whose
generators and commutators are of order 2. Let us index the generators
of $Q$ using $\mathbb{Z}^{2}$, so that $Q$ can be written as
\[
Q=\langle(a_{\uu{v}})_{\uu{v}\in\mathbb{Z}^{2}}\,|\,[[a_{\uu{v}},a_{\uu{w}}],a_{\uu{x}}]=1,a_{\uu{v}}^{2}=1,[a_{\uu{v}},a_{\uu{w}}]^{2}=1\;\forall \uu{v},\uu{w},\uu{x}\in\mathbb{Z}^{2}\rangle.
\]
(It is easy to check that if the relation $[[\cdot,\cdot],\cdot]=1$
holds for the generators, then it also holds for arbitrary elements
of the group). We let $\mathbb{Z}^{2}$ act on $Q$ by translation
of the generators, namely map every $\uu{n}\in\mathbb{Z}^{2}$ to the automorphism
$\varphi_{\uu{n}}$ defined by 
\[
\varphi_{\uu{n}}(a_{\uu{v}})=a_{\uu{v}+\uu{n}}\qquad\forall \uu{v}\in\mathbb{Z}^{2}.
\]
We let $G=Q\rtimes\mathbb{Z}^{2}$. Elements of this group will be
denoted by $(q,\uu{v})$ where $q\in Q$ and $\uu{v}\in\mathbb{Z}^{2}$. 

The group $G$ is finitely generated. For example, the 5-element set
\begin{equation}\label{eq:def S}
  S=\{(a_{0},(0,0)),(\mathbbm{1},(\pm 1,0)),(\mathbbm{1},(0,\pm 1))\}
\end{equation}
generates
$G$. We call the Cayley graph $\Cay(G,S)$ the standard Cayley graph
of $G$. When we do not specify which Cayley graph we are using, we
mean the standard one.

To construct a harmonic function with gradient in $c_{0}$ on $G$,
we will need to have a ``standard form'' for elements of $Q$, and for
this we need a linear order on $\mathbb{Z}^{2}$. Let therefore $\prec$
be some order on $\mathbb{Z}^{2}$ such that $|\uu{v}|<|\uu{w}|\implies \uu{v}\prec \uu{w}$.
We will not need any other property from $\prec$, so the reader can
imagine it as a spiral. It is not very important which norm we take
on $\ZZ^{2}$, but the $\ell^{2}$ norm will be convenient, so we
will use it.

For any linear order $\prec$, any element of $Q$ may be presented
as a product
\begin{equation}
\bigg(\prod_{\uu{v}\prec \uu{w}}[a_{\uu{w}},a_{\uu{v}}]^{\beta_{\uu{v}\uu{w}}}\bigg)a_{\uu{v}_{1}}^{\alpha_{\uu{v}_{1}}}a_{\uu{v}_{2}}^{\alpha_{\uu{v}_{2}}}\dotsb\label{eq:standard presentation}
\end{equation}
where $\uu{v}_{1}\prec \uu{v}_{2}\prec\dotsb$ and where $\beta_{\uu{v}\uu{w}},\alpha_{\uu{v}}\in\{0,1\}$.
To get an element of $Q$ (given as an unordered product of $a_{\uu{v}}$)
into this form, just order the $a_{\uu{v}}$ according to $\prec$, and
whenever you replace $a_{\uu{w}}a_{\uu{v}}$ with $[a_{\uu{w}},a_{\uu{v}}]a_{\uu{v}}a_{\uu{w}}$
(for $\uu{v}\prec \uu{w}$), move the resulting commutator to the extreme left
of the product.
\begin{lem}
The representation (\ref{eq:standard presentation}) is unique. Namely,
if $((\beta_{\uu{v}\uu{w}}),(\alpha_{\uu{v}}))\ne((\beta'_{\uu{v}\uu{w}}),(\alpha_{\uu{v}}'))$
then the corresponding group elements differ.
\end{lem}

\begin{proof}
Let us take $\uu{u}_1,\uu{u}_2\in \ZZ^2$ such that $\uu{u}_1\prec \uu{u}_2$. Let us consider the quotient map $Q \twoheadrightarrow H:=Q/\langle a_{\uu{u}} : \uu{u} \neq \uu{u}_1, \uu{u} \neq \uu{u}_2 \rangle$. Note that 
$$H=\langle a_{\uu{u}_1}, a_{\uu{u}_2} \mid [[a_{\uu{v}},a_{\uu{w}}],a_{\uu{x}}]=1,a_{\uu{v}}^{2}=1,[a_{\uu{v}},a_{\uu{w}}]^{2}=1 \;\forall \uu{v}, \uu{w}, \uu{x}\in\{ \uu{u}_1, \uu{u}_2 \}\rangle.$$ Every element of $H$ can be written as 
\begin{equation}[a_{\uu{u}_2},a_{\uu{u}_1}]^{\beta_{\uu{u}_1\uu{u}_2}}a_{\uu{u}_{1}}^{\alpha_{\uu{u}_{1}}}a_{\uu{u}_{2}}^{\alpha_{\uu{u}_{2}}},
\label{eq:another standard presentation}
\end{equation}
where $\beta_{\uu{u}_1\uu{u}_2},\alpha_{\uu{u}_1}, \alpha_{\uu{u}_2} \in\{0,1\}$, so $H$ has at most 8 elements. On the other hand, the group of $3\times 3$ upper-triangular matrices over $\ZZ_2$ with $1$ on the diagonal satisfies the relations of $H$. But this group has exactly 8 elements, therefore, it is not only a quotient of $H$ but it is isomorphic to $H$. Now, since $H$ has $8$ elements, the representation (\ref{eq:another standard presentation}) is unique. It means that $\beta_{\uu{u}_1\uu{u}_2},\alpha_{\uu{u}_1}, \alpha_{\uu{u}_2}$ are uniquely determined by an element $q \in Q$. Since $\uu{u}_1, \uu{u}_2$ are arbitrary, the representation (\ref{eq:standard presentation}) is unique.
\end{proof}

\subsection{Some 2-dimensional groundwork}

In this section we will prove some lemmas on $2$-dimensional random walk which will be required both for defining our harmonic function and for proving that it has a $c_0$ gradient. 

Let us first set down some extra notation. 
To avoid confusion between balls in the group $Q$ and balls in $\ZZ^2$, we will refer to the latter as \textit{discs}. We will also refer to balls in $\RR^2$ as discs (these will come into play as we approximate our 2-dimensional random walk by Brownian motion).


Our main interest will be in the event that a $2$ dimensional random walk starting at some distance $r$ gets ``close enough'' to the origin before reaching distance $r_2$. Exact definitions are given in the following Lemma.

\begin{lem}
\label{lem:push Z2}For every $K\ge5$ there exists some $\mu=\mu(K)>0$
with the following property. Let $1\le r<\frac{1}{2}r_{2}$ and let
$\uu{\delta}$ be a simple random walk on $\ZZ^{2}$ starting from a point
$\uu{v}$ with $|\uu{v}|=r$ and stopped when first leaving the disc $B(\uu{v},r_{2})$.
Let $E^{\pm}$ be the event that there are no times $t<s$ such that
$|\delta(s)|\le\frac{1}{K}|\delta(t)|\pm|\delta(t)|^{3/4}$. Then 
\begin{equation}
c(K)\mathbb{P}(E^{+})\le\Big(\frac{r}{r_{2}}\Big)^{\mu}\le C(K)\PP(E^{-}).\label{eq:mu E+ E-}
\end{equation}
Further, $\mu(K)\to 0$ as $K\to\infty$.
\end{lem}

We will see later (using Lemma \ref{lem:lawler} below) that in fact $\PP(E^+)\approx \PP(E^-)$. Also, the restriction $K\ge5$ is not necessary, it just simplifies the notation a bit. The lemma in fact holds for any $K>1$.


\begin{proof}
We may assume that $r$ is sufficiently large (depending on $K$) since for any starting point, having the random walk move straight to distance $r(K)$ costs at most some probability depending only on $r(K)$. Thus only the constants
in \eqref{eq:mu E+ E-} are affected by assuming $r>r(K)$.

Consider two dimensional Brownian motion $W$ (see Section 3.4 in \cite{lawler2010random})
starting from $(1,0)$. Let $\sigma_{2}$ be the time it hits the
boundary of a Euclidean disc of radius 2 in $\RR^{2}$. Let $p$ be the
probability that for all $0<t<s<\sigma_2$ we have $|W(s)|>\frac{1}{K}|W(t)|$.

\begin{lem}With these notations,
\begin{equation}
\frac{\ln (K/2)}{\ln K} \le p\le\frac{\ln K}{\ln(2K)}.\label{eq:p log K / log 2K}
\end{equation}
\end{lem}
\begin{proof}Basically, this is because our event is implied if $W$ never hit the disc of
radius $2/K$, but on the other hand is definitely false is $W$ did
hit the disc of radius $1/K$. The inequalities (\ref{eq:p log K / log 2K})
then follow from standard formulas for the hitting probabilities
of Brownian motion, but let us give the details nonetheless.

Indeed, $h(x)=\log |x|$ is a harmonic function on $\mathbb{R}^2\setminus \{(0, 0)\}$, so $h(W(t))$ is a martingale. Define stopping time $T$ to be the time when $W$ hits either $\partial B(0, 2)$ or $\partial B(0,r)$ for some $r<1$. Then $0=h(1,0)=\EE^{(1,0)}(h(W(T)))=(1-P(r))\log(r)+P(r)\log 2$, where $P(r)$ is the probability that $W$ will hit $\partial B(0, 2)$ before $\partial B(0, r)$. Moving terms around proves the lemma.
\end{proof}
Returning to the proof of Lemma \ref{lem:push Z2}, define $\mu=-\log(p)/\log2$.
The further clause of the lemma (i.e.\ that $\mu\to0$ as $K\to\infty$)
is now clear.
We next note that it is sufficient to show (\ref{eq:mu E+ E-}) only for $r_2$ of the form $r_2=r2^{k}$ for some $k\in\ZZ$ (possibly paying in the constants in (\ref{eq:mu E+ E-})). 
Denote $E_{k}^{\pm}$ to be the relevant
event when $r_2=r2^{k}$ (the events depend on $r$ too, of course,
and also on the starting point $v$, but let us not carry that in
the notation). We wish to compare $E_{k}^{\pm}$ to $E_{k+1}^{\pm}$.
For this purpose let $\tau$ be the first time $\delta$ left the
disc $B_{r2^{k}}(\uu{0})$. Start a random walk
$R$ and a Brownian motion $W$ from $\delta(\tau)$ and couple them using the
Skorokhod embedding (see \cite[\S 3]{lawler2010random}). Let $\tau_{R}$ be the
time $R$ left the disc of radius $B_{r2^{k+1}}(\uu{0})$, let $\tau_{W}$
be the time $W$ left the disc of radius $2|\delta(\tau)|$ and let $\sigma\coloneqq\max\{\tau_{R},\tau_{W}\}$.

We first estimate the probability that $R$ and $W$ differ significantly. For this purpose note that the expected time before exiting $B_L(\uu{0})$ when starting at $\uu{0}$ is not greater than $CL^2$ (both for the random walk and the Brownian motion), hence by Markov's inequality $\PP(\sigma>r_2^{9/4})\le Cr_2^{-1/4}$. 
On the other hand, the probability that $|W-R|$ is larger than $t^{1/4}\sqrt{\log t}$ decays exponentially \cite[Theorem 3.4.2]{lawler2010random} so we can estimate
\begin{align*}
  \lefteqn{\PP\left(\exists~ t\in[0,\sigma]:|W(t)-R(t)|\ge \tfrac12 r_2^{3/4}\right)}\quad\quad & \\
  & \le \PP\left(\sigma>r_2^{9/4}\right)+ \PP\left(\exists~ t\in[0, r_2^{9/4}]:|W(t)-R(t)|\ge \tfrac12 r_2^{3/4}\right)   \\ 
& \le Cr_2^{-1/4}+ C\exp\left(-Cr_2^{1/4}/\sqrt{\log r_2}\right)\le Cr_2^{-1/4}.
\end{align*}
Denote this event by $D_{1}$.

Now, if there exist $t<s<\sigma$ such that $|R(s)|<\frac{1}{K}|R(t)|-|R(t)|^{3/4}$, then the same inequality holds for $t'<s$ satisfying $|R(t')|\ge r2^k$ (for $r$ sufficiently large such that $\frac 1K x-x^{3/4}$ is increasing on $[r,\infty)$). It follows under $\neg D_1$ that $|W(s)|<\frac{1}{K}|W(t')|$. Also, if $|W(s)|<\frac{1}{K}|W(t)|$ for some $t<s<\sigma$ then under $\neg D_1$ we have $|R(s)|<\frac{1}{K}|R(t)|+(r2^k)^{3/4}$. Hence $|R(s)|<\frac{1}{K}|R(t')|+|R(t')|^{3/4}$ for some $t'<s$.
This almost finishes the lemma. The only problem is that $\tau_{R}$ and $\tau_{W}$ differ slightly. 

Assume first that $\tau_{W}<\tau_{R}$ i.e.\ the Brownian motion
exited first. In this case, under $\neg D_{1}$, we must have $|R(\tau_{W})|>r2^{k+1}-\frac12(r2^{k})^{3/4}$.
Let $D_{2}$ be the event that after $\tau_{W}$ we have that $R$
hits $B_{r2^{k}}(\uu{0})$ before exiting $B_{r2^{k+1}}(\uu{0})$. Standard estimates 
for hitting times of balls of random walk give that $\PP(D_{2}\setminus D_1)\le C(r2^{k})^{-1/4}$. (These estimates are similar to the estimates for the Brownian motion explained above, with $h$ replaced by its discrete analog $a$, which by Proposition 4.4.2 and Theorem 4.4.4 in \cite{lawler2010random} satisfies $a(x)=\log |x|+O(|x|^{-2})$ on $\ZZ^2$)

The second case is $\tau_{R}<\tau_{W}$. An identical argument shows
that the event that the Brownian motion reached $B(0,r2^{k})$ before
exiting too (denote this event by $D_{3}$) has $\PP(D_{3}\setminus D_1)\le C(r2^{k})^{-1/4}$. 

Assume now that $D=D_1\cup D_2\cup D_3$ did not occur, and that there
are $t<s<\tau_{R}$ such that $|R(s)|<\frac{1}{K}|R(t)|-|R(t)|^{3/4}$ (this is $\neg E_{k+1}^-$). Then $\neg D_1$ implies 
that there are $t<s<\tau_{R}$ such that $|W(s)|<\frac{1}{K}|W(t)|$. On $\neg D_2$ we get that in fact $t<s<\tau_{W}$, since in the case $\tau_{W}<\tau_{R}$ for $\tau_W\le s<\tau_R$ and $t<\tau_R$ we have 
$$\frac{1}{K}|W(t)|\le\frac{1}{K}\left(r2^{k+1}+\tfrac12 (r2^k)^{\frac{3}{4}}\right)\le r2^k-\tfrac12(r2^k)^{\frac{3}{4}}\le |W(s)|.$$
On the other hand, from this last event we can similarly conclude that there are $t<s<\tau_{R}$
such that $|R(s)|<\frac{1}{K}|R(t)|+|R(t)|^{3/4}$. Scaling and rotation
invariance of Brownian motion gives that the probability of the Brownian
motion event is exactly $1-p$. We get
\begin{align*}
\PP(E_{k+1}^{+}) & \le\PP(E_{k}^{+})(p+\PP(D))\le\PP(E_{k}^{+})(p+C(K)(r2^{k})^{-1/4})\\
\PP(E_{k+1}^{-}) & \ge\PP(E_{k}^{-})(p-\PP(D))\ge\PP(E_{k}^{-})(p-C(K)(r2^{k})^{-1/4}).
\end{align*}
Using these inequalities inductively gives
\[
c(K)\PP(E_{k}^{+})\le p^{k}\le C(K)\PP(E_{k}^{-}).
\]
Since $p^{k}=(2^{-k})^{\mu}$, this finishes the proof.
\end{proof}
From now on, all constants denoted by $c$ and $C$ may depend on the $K$ chosen
above. The same holds for constants implicit in ``sufficiently large''
statements, e.g.\ when we say ``$n$ is sufficiently large'' we mean
$n\ge C$ for some $C$ which may depend on $K$.
\begin{lem}
\label{lem:lawler}Let $\delta$ be random walk on $\ZZ^{2}$ starting
from some $\uu{n}\ne(0,0)$, let $r>|\uu{n}|$ and let $\tau_{r}$ be the first
time $|\delta(t)|\ge r$. Let $\sigma$ be the stopping time
\[
\sigma\coloneqq\min\Big\{s:\exists t<s\textrm{ such that }|\delta(s)|\le \frac{1}{K}|\delta(t)|+|\delta(t)|^{3/4}\Big\}.
\]
Let $D$ be the event that $\sigma<\tau_{r}$ but that for all $t<s<\tau_{r}$
\[
|\delta(s)|>\frac{1}{K}|\delta(t)|-|\delta(t)|^{3/4}.
\]
Then
\begin{equation}
\PP(D)\le C\Big(\frac{|\uu{n}|}{r}\Big)^{\mu}|\uu{n}|^{-1/4}.\label{eq:lawler}
\end{equation}
\end{lem}

\begin{proof}
Notice that we can assume $|\uu{n}|$ is sufficiently large (depending
on $K$), as this only changes the constant in (\ref{eq:lawler}).
Assume therefore that $|\uu{n}|>C_{1}$ for some $C_{1}$ to be fixed later.

We prove (\ref{eq:lawler}) by induction on $r/|\uu{n}|$. Let $A>0$ be
some number to be chosen later (depending only on $K$). Assume therefore
that we already know that $\PP(D)\le A(|\uu{n}|/r)^{\mu}|\uu{n}|^{-1/4}$ for
all $|\uu{n}|>C_{1}$ and $r$ such that $r<q|\uu{n}|$ for some $q$. We will
now show that the same claim holds (with the same $A$ and $C_1$) whenever $r<2q|\uu{n}|$
and this will show (\ref{eq:lawler}).

Divide $D$ according to the scale of $\sigma$, namely let 
\[
D(i)=D\cap\{\tau_{2^{i}|\uu{n}|}\le\sigma<\tau_{2^{i+1}|\uu{n}|}\}.
\]
(for $i=0$ we define $\tau_{|\uu{n}|}=0$).  Notice that $i$ is bounded
above by $\log_{2}(r/|\uu{n}|)$ as $D$ implies $\sigma<\tau_{r}$. Now,
$D(i)$ requires that the walk did not ``dive'' to $\frac{1}{K}|\delta(t)|+|\delta(t)|^{3/4}$
until reaching $2^{i}|\uu{n}|$, that it dived to somewhere between $\frac{1}{K}|\delta(t)|+|\delta(t)|^{3/4}$
and $\frac{1}{K}|\delta(t)|-|\delta(t)|^{3/4}$ at scale $2^{i}|n|$
and that it dived no deeper than $\frac{1}{K}|\delta(t)|-|\delta(t)|^{3/4}$
at higher scales. Formally, 
we define $\sigma'(i)$ to be the stopping time
\[
\sigma'(i)\coloneqq\min\{s\ge \tau_{2^{i}|\uu{n}|}:\exists~ t<s\textrm{ such that }|\delta(s)|\le \frac{1}{K}|\delta(t)|+|\delta(t)|^{3/4}\}.
\]
Of course, under $D(i)$ we have $\sigma'(i)=\sigma$, but it will be convenient that $\sigma'(i)$ depends only on times after $\tau_{2^i|\uu{n}|}$.
Define the following events
\begin{align*}
D_{2}(i) & \coloneqq\Big\{\forall~ t<s<\tau_{2^{i}|\uu{n}|},~|\delta(s)|>\frac{1}{K}|\delta(t)|+|\delta(t)|^{3/4}\Big\}\\
D_{3}(i) & \coloneqq\Big\{\sigma'(i)<\tau_{2^{i+1}|\uu{n}|}\Big\}
\cap\Big\{\forall ~\tau_{2^{i}|\uu{n}|}\le t<s<\tau_{2^{i+1}|\uu{n}|},~|\delta(s)|>\frac{1}{K}|\delta(t)|-|\delta(t)|^{3/4} \Big\}\\
D_{4}(i) & \coloneqq\Big\{\forall~\tau_{2^{i+1}|\uu{n}|}\le t<s<\tau_{r},~|\delta(s)|>\frac{1}{K}|\delta(t)|-|\delta(t)|^{3/4}\Big\}.
\end{align*}
We get that $D(i)\subseteq D_{2}(i)\cap D_{3}(i)\cap D_{4}(i)$. Now,
these three events are ``essentially independent''. Indeed, each one
looks at only one part of the walk, and their only ``interaction'' is
via the values of $\delta(\tau_{2^{i}|\uu{n}|})$ and $\delta(\tau_{2^{i+1}|\uu{n}|})$. 

Now, for $D_{2}$ we can estimate its probability from Lemma \ref{lem:push Z2}
and we get 
\[
\mathbb{P}(D_{2}(i))\le C2^{-\mu i}.
\]
To estimate $D_{4}(i)$ let us condition on $\delta(\tau_{2^{i+1}|\uu{n}|})$.
Let $E$ be the event that for all $t\ge\tau_{2^{i+1}|\uu{n}|}$ there
is no $s$ with $t<s<\tau_{r}$ such that $|\delta(s)|\le\frac{1}{K}|\delta(t)|+|\delta(t)|^{3/4}$.
The probability of the event $E$ can be upper bounded by Lemma \ref{lem:push Z2},
while the event $D_{4}(i)\setminus E$ is exactly the event $D$ after
time $\tau_{2^{i+1}|\uu{n}|}$ so it can be estimated by our induction
hypothesis. We get
\begin{align}
\mathbb{P}(D_{4}(i)\,|\,\delta(\tau_{2^{i+1}|\uu{n}|})) & \le C\bigg(\frac{|\delta(\tau_{2^{i+1}|\uu{n}|})|}{r}\bigg)^{\mu}\Big(1+A|\delta(\tau_{2^{i+1}|\uu{n}|})|^{-1/4}\Big)\nonumber \\
 & \le C\bigg(\frac{2^{i}|\uu{n}|}{r}\bigg)^{\mu}\Big(1+A(2^{i+1}|n|)^{-1/4}\Big).\label{eq:estimate B4}
\end{align}
Notice that we used in the second inequality $|\delta(\tau_{2^{i+1}|\uu{n}|})|\le2^{i+1}|\uu{n}|+1\le C2^{i}|\uu{n}|$.
Notice also that for the last $i$ the event $D_{4}(i)$ is degenerate
(i.e.\ $\PP(D_{4}(i))=1$) as $\tau_{2^{i+1}|\uu{n}|}>\tau_{r}$ but in
this case (\ref{eq:estimate B4}) is trivial as the right-hand side
is bigger than 1 (for a sufficiently large $C$). This also takes care
of the induction base.

To estimate the probability of $D_{3}$, let $t$ be the time from the definition of $\sigma'(i)$ and denote $s=\sigma'(i)$ for short. On the one hand, the definition of $\sigma'(i)$ gives that $|\delta(s)|\le\frac 1K|\delta(t)|+|\delta(t)|^{3/4}$. On the other hand, the definition of $D_3(i)$ gives that the random walk after $s$ gets to $2^{i+1}|\uu{n}|$ without going into the disc $\{\uu{v}:|\uu{v}|<\frac 1K|\delta(t)|-|\delta(t)|^{3/4}\}$. Standard estimates for escape probabilities from balls that we already explained above give that 
\begin{align}
  &\PP(D_3(i)|\delta(s),\delta(t))\le \frac{C|\delta(t)|^{3/4}}{|\delta(s)|}, \nonumber\\
  \intertext{which we integrate to get}
&\PP(D_{3}(i)\,|\,\delta(\tau_{2^{i}|\uu{n}|}))\le\EE\Big(\frac{C|\delta(t)|^{3/4}}{|\delta(s)|}\Big)\le\frac{C(2^{i+1}|\uu{n}|)^{3/4}}{2^{i}|\uu{n}|}.\label{eq:10.5}
\end{align}
Multiplying these three estimates we get
\begin{align*}
\PP(D(i)) & \le\PP(D_{2}(i)\cap D_{3}(i)\cap D_{4}(i))\stackrel{(*)}{=}\EE\PP(D_{2}(i)\cap D_{3}(i)\cap D_{4}(i)\,|\,\delta(\tau_{2^{i+1}|n|}))\\
 & \stackrel{\mathclap{{(M)}}}{\le}\EE\PP(D_{2}(i)\cap D_{3}(i)\,|\,\delta(\tau_{2^{i+1}|\uu{n}|}))\cdot C\Big(\frac{2^{i}|\uu{n}|}{r}\Big)^{\mu}\Big(1+A(2^{i+1}|\uu{n}|)^{-1/4}\Big)\\
 & \stackrel{(*)}{=}\EE\PP(D_{2}(i)\cap D_{3}(i)\,|\,\delta(\tau_{2^{i}|\uu{n}|}))\cdot C\Big(\frac{2^{i}|\uu{n}|}{r}\Big)^{\mu}\Big(1+A(2^{i+1}|\uu{n}|)^{-1/4}\Big)\\
 & \stackrel{\mathclap{{(M)}}}{\le}\EE\PP(D_{2}(i)\,|\,\delta(\tau_{2^{i}|\uu{n}|}))\frac{C(2^{i+1}|n|)^{3/4}}{2^{i}|\uu{n}|}\Big(\frac{2^{i}|\uu{n}|}{r}\Big)^{\mu}\Big(1+A(2^{i+1}|\uu{n}|)^{-1/4}\Big)\\
 & \stackrel{\mathclap{(*)}}{=}\PP(D_{2}(i))\frac{C(2^{i+1}|\uu{n}|)^{3/4}}{2^{i}|\uu{n}|}\Big(\frac{2^{i}|\uu{n}|}{r}\Big)^{\mu}\Big(1+A(2^{i+1}|\uu{n}|)^{-1/4}\Big)\\
 & \le C2^{-\mu i}\cdot\frac{C}{(2^{i}|\uu{n}|)^{1/4}}\cdot\Big(\frac{2^{i}|\uu{n}|}{r}\Big)^{\mu}\Big(1+A(2^{i+1}|\uu{n}|)^{-1/4}\Big)\\
 & \le\Big(\frac{|\uu{n}|}{r}\Big)^{\mu}\frac{1}{(2^{i}|\uu{n}|)^{1/4}}\Big(C+CA(2^{i}|\uu{n}|)^{-1/4}\Big).
\end{align*}
In the inequalities marked by $(M)$ we have used the strong Markov
property. In the first in order to claim that conditioning on $\delta(\tau_{2^{i+1}|\uu{n}|})$
makes $D_{4}$ independent of $D_{2}\cap D_{3}$
and in the second to claim that conditioning
on $\delta(\tau_{2^{i}|\uu{n}|})$ makes $D_{3}$ independent of $D_{2}$.
In the three equalities marked by $(*)$ we have used the conditional
expectation formula. In the first we added a conditioning over $\delta(\tau_{2^{i+1}|\uu{n}|})$.
In the second we integrated the conditioning over $\delta(\tau_{2^{i+1}|\uu{n}|})$
and immediately added a conditioning over $\delta(\tau_{2^{i}|\uu{n}|})$.
In the third we integrated the conditioning over $\delta(\tau_{2^{i}|\uu{n}|})$. 

Summing over $i$ gives
\[
\mathbb{P}(D)\le\Big(\frac{|\uu{n}|}{r}\Big)^{\mu}|\uu{n}|^{-1/4}\Big(C_{2}+C_{3}A|\uu{n}|^{-1/4}\Big).
\]
Here we have simply named the constants that appear in the last expression
$C_{2}$ and $C_{3}$, they did not appear before. We choose $C_{1}=(2C_{3})^{4}$
and $A=2C_{2}$ and get (recall that $|\uu{n}|>C_{1}$)
\[
C_{2}+AC_{3}|\uu{n}|^{-1/4}<C_{2}+\frac{A}{2}=A.
\]
This terminates the induction and proves (\ref{eq:lawler}).
\end{proof}

\begin{cor}
\label{cor:Lawler}Let $\delta$, $\uu{n}$, $r$ and $\tau_{r}$ be as
in Lemma \ref{lem:lawler}. Let $D$ be the event that for all $t<s<\tau_{r}$
\[
|\delta(s)|>\frac{1}{K}|\delta(t)|-|\delta(t)|^{3/4}.
\]
Then $\PP(D)\le C(|\uu{n}|/r)^{\mu}$.
\end{cor}

\begin{proof}
The $D$ here is simply the union of the event $E^{+}$ from Lemma
\ref{lem:push Z2} and the event $D$ from Lemma \ref{lem:lawler}.
Summing the conclusions of these two lemmas gives the corollary.
\end{proof}

\subsection{A harmonic function with \texorpdfstring{$c_0$}{c0} gradient.}

We now have in our possession everything needed to define our function.
We first pick $K>5$ to be some absolute constant such that $\mu(K)<\frac{1}{24}$
($\mu$ from Lemma \ref{lem:push Z2}). For a group element $g=(q,\uu{n})$ let
$\beta_{\uu{v}\uu{w}}(g)$ and $\alpha_{\uu{v}}(g)$ be the coefficients from the
representation (\ref{eq:standard presentation}) of $q$. We now
define the following functions on $G$.
\begin{align}
\phi(g;\uu{v}) & \coloneqq\mathbbm{1}\{\exists \uu{w}\in\ZZ^2:|\uu{w}|>K|\uu{v}|,\beta_{\uu{v}\uu{w}}(g)\ne0\}\qquad \uu{v}\in\ZZ^{2}\nonumber \\
\mathcal{P}(g) & \coloneqq\prod_{\uu{v}\in\ZZ^{2}}\Big(1-\frac{1}{\sqrt{|\uu{v}|+2}}\Big)^{\phi(g;\uu{v})}\label{eq:def push}\\
\psi(g;s) & \coloneqq\max\bigg\{\ell\le\tfrac{1}{2}s:\begin{array}{l}
\exists \uu{w}\in B_{2s}(\uu{0})\setminus B_s(\uu{0}),\exists \uu{v}\prec \uu{w}\textrm{ s.t. }\beta_{\uu{v}\uu{w}}(g)\ne0,\\
\forall \uu{x}\in\ZZ^{2}\;(|\uu{x}-\uu{w}|<\ell\implies\alpha_{\uu{x}}(g)=0)
\end{array}\bigg\}\label{eq:def Psi}\\
\mathcal{C}(g) & \coloneqq\prod_{L=1}^{\infty}\Big(1-\frac{1}{2^{L/2}}\Big)^{\psi(g;2^{L})}.\label{eq:def connect}
\end{align}
In the definition of $\psi$, we understand that if there are no
such $\ell$ (e.g.\ $\beta_{\uu{v}\uu{w}}=0$ for all $\uu{w}\in B_{2s}(\uu{0})\setminus B_s(\uu{0})$
and all $\uu{v}\prec \uu{w}$) then $\psi=0$. In particular, almost all terms
in the definition of $\mathcal{C}$ are 1.  The use of the letter
$\mathcal{C}$ here is not accidental --- this is a connectivity
term analogous to the one we used in Theorem \ref{lamplighter}. The letter $\mathcal{P}$
was chosen as this factor ``pushes'' the random walk away from the center,
unlike what normal random walk on $\ZZ^{2}$ would be inclined to
do.

Let $X(t)=(q(t),\uu{v}(t))$ be random walk on $G$. Let $r$ be some number
and let $T_{r}$ be the exit time of a disc of radius $r$, namely
\begin{equation}
T_{r}\coloneqq\min\{t:|\uu{v}(t)|\ge r\}.\label{eq:def stop time}
\end{equation}
Here and below, whenever we talk about ``exit time from a disc'' we
always mean the exit time of the walk on $\ZZ^{2}$. 
Similarly, the
notation $B_r(\uu{v})$ will always stand for the $\ZZ^{2}$ open disc
i.e.\ for $\{\uu{w}:|\uu{v}-\uu{w}|<r\}$.

We are now ready to define our function $h$. We would have liked
to define it as 
\[
\lim_{r\to\infty}r^{\mu}\mathbb{E}^{g}(\mathcal{P}(X(T_{r}))\mathcal{C}(X(T_{r}))).
\]
However, this limit probably does not exist --- the hierarchical
structure of $\mathcal{C}$ probably means that to have any chance
of convergence we must at least require to take $r$ only along powers
of 2. In order to avoid these difficulties we will simply take a subsequential
limit. Indeed, Corollary \ref{lem:only push} below promises us that
\[
r^{\mu}\mathbb{E}^{qn}(\mathcal{P}(X(T_{r}))\mathcal{C}(X(T_{r})))\le C(|\uu{n}|+1)^{\mu}\qquad\forall q\in Q,\uu{n}\in\ZZ^{2},r>0.
\]
This means that there exists a subsequence $r_{k}\to\infty$ such
that the limit exists for every $\uu{n}$ and every $q$. Define
\begin{equation}
h(g)=\lim_{k\to\infty}r_{k}^{\mu}\mathbb{E}^{g}(\mathcal{P}(X(T_{r_{k}}))\mathcal{C}(X(T_{r_{k}}))).\label{eq:def h}
\end{equation}
The limit is clearly harmonic. 

The next milestones in the proof are as follows. We will first prove
Corollary \ref{lem:only push} just mentioned (all the lemmas up to that
point will be used for it). We will then prove a few results on how
$h$ changes in response to perturbations, ending by showing that
$\nabla h\in c_{0}$. 

\subsubsection*{\textbf{Notation. }}

For a random walk $X$ on the group $G$, we say that $\delta$ is
the random walk on $\ZZ^{2}$ corresponding to $X$ if whenever $X$
moves from $(q,\uu{n})$ to $(q,\uu{n}+\uu{e})$ for some generator $\uu{e}$ of $\ZZ^{2}$,
$\delta$ moves from $\uu{n}$ to $\uu{n}+\uu{e}$. The times when $X$ moves from
$(q,\uu{n})$ to $(qa_{\uu{n}},\uu{n})$ do not count for $\delta$, so $X$ and
$\delta$ have different times, and $\delta$ is a simple (i.e.\ non-lazy)
random walk on $\ZZ^{2}$.

When we talk about the \emph{projection} of $X$ to $\ZZ^2$, we will mean the $\ZZ^2$ coordinate of $X$ (i.e.~without a time change). It is a lazy random walk on $\ZZ^2$.


\begin{lem}
\label{lem:pre only push }Let $g\in G$, let $X$ be random walk
on $G$ starting from $g$ and let $\delta$ be the corresponding $\ZZ^{2}$ walk.
Let $0<n<r$ and let $D$ be the event that there exist times $t<s<\tau_{r}$
such that $|\delta(s)|<\frac{1}{K}|\delta(t)|-|\delta(t)|^{3/4}$
and such that $n\le|\delta(s)|$. Then
\[
\EE(\mathcal{P}(X_{T_{r}})\cdot\mathbbm{1}\{D\})\le Ce^{-cn^{1/4}}\bigg(\frac{n}{r}\bigg)^{\mu}.
\]
\end{lem}
The use of the letter $D$ here requires explanation. We use $D$ throughout to denote ``bad events'', but here ``bad'' means after weighting by $\mathcal{P}$. The point here is that this weighting makes the event $D$, which is normally ``good'' (typical), to be ``bad'' (atypical) and its contribution to the expectation is small.
\begin{proof}
For any $t<s$ and $y\in[0,\infty)$ let $E(t,s,y)$ be the event that $s<\tau_{r}$, that
they satisfy the conditions above and are maximal for this property, and that $|\delta(t)|=y$. 
Formally,
\begin{align*}
E(t,s,y) & \coloneqq\Big\{|\delta(t)|=y\Big\}\cap \Big\{\forall t'\in(t,\tau_{r}),\forall s'\in(t',\tau_{r}],\neg F(t',s')\Big\}\\
 & \qquad\cap\;\Big\{\forall s'\in(s,\tau_{r}],\neg F(t,s')\Big\}\cap F(t,s)\\
F(t,s) & \coloneqq\Big\{|\delta(s)|<\frac{1}{K}|\delta(t)|-|\delta(t)|^{3/4},|\delta(s)|\ge n\Big\}.
\end{align*}
We get that the events $E(t,s,y)$ are disjoint and that $D=\bigcup_{t<s,y}E(t,s,y)$. 

Examine now the random walk $X$ on $G$,  and condition $X$ on
the corresponding $\ZZ^{2}$ walk $\delta$ for some value of $\delta$ for
which $E(t,s,y)$ occurred. Denote by $x$ the value of $X$ at the
first time corresponding to $s$, i.e.\ its value after doing exactly
$s$ steps in the $\ZZ^{2}$ directions (if $X$ does afterwards some
steps in the $a_{0}$ then there will be a few times for $X$ that
correspond to $s$, but we take the first).  Let $D_{2}\subseteq E(t,s,y)$
be the event 
\[
D_{2}\coloneqq\{\forall \uu{v}\in B_{\ell}(\delta(t)),\,
\alpha_{\uu{v}}(x)=0\}
\qquad \ell\coloneqq\lfloor \tfrac12 |\delta(t)|^{3/4}\rfloor.
\]
To estimate the probability of $D_{2}$ note that $X$ visited $\delta(t)$
and at least $\ell$ 
different such $v$-s before the time corresponding to $s$. Denote
these $v$-s by $v_{1},\dotsc,v_{\ell}$. For each $v_{i}$, $\alpha_{v_{i}}(x)$
is the end point of a lazy random walk on $\{0,1\}$ starting from
$\alpha_{v_{i}}(g)$, of at least one step (whenever $\delta$ visits
$v_{i}$ the walk does a number of steps with exponential distribution
with expectation $\frac{1}{5}$). Hence $\PP(\alpha_{v_{i}}(x)=0)<1-c$
for some $c$. Further, conditioning on $\delta$ these $\alpha_{v_{i}}$
are independent. Hence 
\[
\mathbb{P}(D_{2}\,|\,\delta)\le(1-c)^{\ell}.
\]
Integrating the conditioning gives $\PP(D_{2})<e^{-c\ell}\PP(E(t,s,y))$. 

Next let $\theta>0$ be some sufficiently small constant to be chosen
later. Let $\uu{v}\in\ZZ^{2}$
and let $D_{3}(\uu{v})=D_3(t,s,y,\uu{v})$ be the event that 
\begin{multline*}
D_{3}(\uu{v})\coloneqq E(t,s,y)\cap\{|\uu{v}-\delta(t)|<\tfrac{1}{2}|\delta(t)|^{3/4}\}\cap \{\alpha_{\uu{v}}(x)\ne0\}\;\cap\\
\bigg\{\Big|\Big\{ \uu{w}:|\uu{w}|<\frac{1}{K}|\delta(t)|-\frac{1}{2}|\delta(t)|^{3/4},\beta_{\uu{w}\uu{v}}(X_{T_{r}})\ne0)\Big\}\Big|<\theta|\delta(t)|^{3/4}\bigg\}.
\end{multline*}
Our goal is to estimate $\PP(D_{3}(\uu{v}))$. Define
\[
s'\coloneqq\min\Big\{ u>s:|\delta(u)|>\frac{1}{K}|\delta(t)|-\frac{1}{2}|\delta(t)|^{3/4}\Big\}.
\]
Now, $\delta$ did not return to $\uu{v}$ between $s$ and $s'$ (except
perhaps at $s'$, if $n$ is small) and hence $\alpha_{\uu{v}}(x)=\alpha_{\uu{v}}(x')$
where $x'$ is the value of $X$ at the first time corresponding to
$s'$. Let $\uu{w}\in\ZZ^{2}$ and assume $\delta$ visited $\uu{w}$ between
$s$ and $s'$. Let $\Delta=\Delta_{\uu{w}\uu{v}}=\beta_{\uu{w}\uu{v}}(x')-\beta_{\uu{w}\uu{v}}(x)$.
Then $\Delta$ is the value of lazy random walk on $\ZZ/2\ZZ$ with
jumps $\alpha_{\uu{v}}(x)\ne0$ and at least one step. In particular it
takes any pregiven value with probability at most $1-c$ for some
$c>0$. 

The random $X$ may have changed $\beta_{\uu{w}\uu{v}}$ afterwards in many
ways, it may have gone back to $\uu{v}$, changed $\alpha$, then gone
back to $\uu{w}$ etc. So $\beta_{\uu{w}\uu{v}}(X(T_{r}))-\beta_{\uu{w}\uu{v}}(x')$ is arbitrary,
but it is independent of $\Delta$, after conditioning on $\delta$.
Hence $\beta_{\uu{w}\uu{v}}(X(T_{r}))$ takes any pregiven value with probability
at most $1-c$. In particular, $\PP(\beta_{\uu{w}\uu{v}}(X_{T_{r}})=0\,|\,\delta)<1-c$.
The conditioning on $\delta$ (all the way to $\tau_r$) also makes these events all independent.
Since we are in $E(t,s,y)$, there are at least $\ell$ 
such $\uu{w}$. Standard estimates for sums of Bernoulli variables show
that for $\theta$ sufficiently small we get
\[
\PP(D_{3}(\uu{v})\,|\,\delta)\le Ce^{-c\ell}.
\]
Fix $\theta$ to satisfy this property. Integrating over $\delta$
gives
\[
\PP(D_{3}(\uu{v}))\le Ce^{-c\ell}\PP(E(t,s,y)).
\]

For a fixed $t<s$ and $y$ write
\begin{multline*}
  \EE\big(\mathcal{P}(X_{T_{r}})\mathbbm{1}\{E(t,s,y)\}\big)\\
  \le \PP(D_{2})+\sum_{\uu{v}}\PP(D_{3}(\uu{v}))
+\;\EE\bigg(\mathcal{P}(X_{T_{r}})\mathbbm{1}\Big\{ E(t,s,y)\setminus\Big(D_{2}\cup\bigcup_{\uu{v}}D_{3}(\uu{v})\Big)\Big\}\bigg)
\end{multline*}
(recall that $\mathcal{P}\le1$ always). The first two terms are estimated
by $Ce^{-c\ell}\brmul\PP(E(t,s,y))$ (the sum over $\uu{v}$
changes only the value of the constant in the exponent, as there are
only $C|\delta(t)|^{3/2}$ candidates for $\uu{v}$). As for the third
term, note that if $D_{2}$ did not happen then there is at least
one $\uu{v}$ such that $|\uu{v}-\delta(t)|<\frac{1}{2}|\delta(t)|^{3/4}$ and
$\alpha_{\uu{v}}(x)\ne0$. For that $\uu{v}$, the fact that $D_{3}(\uu{v})$ did
not happen shows that there are at least $\theta|\delta(t)|^{3/4}$
values of $\uu{w}$ with $|\uu{w}|<\frac{1}{K}|\delta(t)|-\frac{1}{2}|\delta(t)|^{3/4}$
and $\beta_{\uu{w}\uu{v}}(X_{T_{r}})\ne0$. But these two conditions mean that
$K|\uu{w}|<|\uu{v}|$ so $\phi(X_{T_{r}};\uu{w})=1$. Hence we get
\begin{align*}
\mathcal{P}(X_{T_{r}}) & \stackrel{\textrm{(\ref{eq:def push})}}{=}\prod_{\uu{w}}\bigg(1-\frac{1}{\sqrt{|\uu{w}|+2}}\bigg)^{\phi(X_{T_{r}};\uu{w})}\\
 & \le\bigg(1-\frac{1}{\sqrt{|\delta(t)|/K}}\bigg)^{\theta|\delta(t)|^{3/4}}\le\exp(-c|\delta(t)|^{1/4}).
\end{align*}
(The constant $c$ in the last term depends on $K$ and $\theta$,
but these are absolute constants, so the notation makes sense). Thus
the third term is at most $\exp(-c|\delta(t)|^{1/4})\PP(E(s,t,y))$
and summing the three estimates gives
\begin{equation}
\EE\big(\mathcal{P}(X(T_{r}))\mathbbm{1}\{E(t,s,y)\}\big)\le C\exp(-c|\delta(t)|^{1/4})\PP(E(t,s,y)).\label{eq:P E(s,t)}
\end{equation}
We now turn our attention to the scale of $\delta(t)$. Namely, for
every $i$ let 
\[
E_{i}=\bigcup_{\substack{t<s\\2^in\le y<2^{i+1}n}}E(s,t,y)
\]
Notice that $i$ cannot be negative, as $|\delta(t)|<n$ implies
in particular $|\delta(s)|<n$ which contradicts the definition of
$E(t,s,y)$ above. On the other hand, $i$ is upper bounded by $\lceil\log_{2}(r/n)\rceil$.
Let $\sigma$ be the time defined (we define it only on $E_{i}$)
by
\[
\sigma=\min\{u\ge s:|\delta(u)|>2^{i+1}n\}.
\]
The event $E_{i}$ implies that there are no $\sigma\le t'<s'$ with
$|\delta(s')|<\frac{1}{K}|\delta(t')|-|\delta(t')|^{3/4}$. By corollary
\ref{cor:Lawler} we get
\begin{equation}
\PP(E_{i})\le C\bigg(\frac{2^{i+1}n}{r}\bigg)^{\mu}.\label{eq:P(Ei) only push}
\end{equation}
We get
\begin{align*}
\EE(\mathcal{P}(X(T_{r}))\mathbbm{1}\{D\}) & \stackrel{\mathclap{(*)}}{\le}\sum_{t<s,y}\EE(\mathcal{P}(X(T_{r}))\mathbbm{1}\{E(t,s,y)\})\\
 & \stackrel{\mathclap{\textrm{(\ref{eq:P E(s,t)})}}}{\le}\sum_{t<s,y}C\exp(-c|\delta(t)|^{1/4})\PP(E(t,s,y))\\
 & \stackrel{\mathclap{(**)}}{\le}\,\sum_{i=0}^{\lceil\log_{2}(r/n)\rceil}C\exp(-c(2^{i}n)^{1/4})\PP(E_{i})\\
 & \stackrel{\mathclap{\textrm{(\ref{eq:P(Ei) only push})}}}{\le}\,\sum_{i=0}^{\lceil\log_{2}(r/n)\rceil}C\exp(-c(2^{i}n)^{1/4})\bigg(\frac{2^{i+1}n}{r}\bigg)^{\mu}\\
 & \le C\exp(-cn^{1/4})\bigg(\frac{n}{r}\bigg)^{\mu}.
\end{align*}
In $(*)$ we used the fact that $D=\bigcup_{t<s,y}E(t,s,y)$. In $(**)$
we used that the $E(s,t,y)$ are disjoint events to replace a sum of
probabilities with the probability of a union, and also that under
$E_{i}$ we have $|\delta(t)|\ge2^{i}n$. The last inequality is a straightforward
calculus exercise. The lemma is thus proved.
\end{proof}
\begin{cor}
\label{lem:only push}Let $g=(q,\uu{n})$, let $X$ be random walk on
$G$ starting from $g$. Let $r>|\uu{n}|$. Then
\begin{equation}
\EE(\mathcal{P}(X(T_{r})))\le C\Big(\frac{|\uu{n}|+1}{r}\Big)^{\mu}.\label{eq:only push}
\end{equation}
\end{cor}

\begin{proof}
For $\uu{n}\ne(0,0)$ the corollary follows immediately from corollary
\ref{cor:Lawler} and lemma \ref{lem:pre only push }. For $\uu{n}=(0,0)$
use the strong Markov property at time $T_{1}$ to get 
\[
\EE^{q}(\mathcal{P}(X(T_{r}))=\EE^{q}(\EE^{X(T_{1})}(\mathcal{P}(X(T_{r}))))\le\mathbb{E}^{q}Cr^{-\mu}=Cr^{-\mu}.\qedhere
\]

\end{proof}
\begin{cor}
\label{cor:h < n^eta}$h(q,\uu{n})\le C(|\uu{n}|+1)^{\mu}$
\end{cor}

\begin{proof}
This follows immediately from corollary \ref{lem:only push}, the
fact that $\mathcal{C}\le1$ and the definition of $h$, (\ref{eq:def h}).
\end{proof}

\begin{lem}
\label{lem:generator P}Let $q\in Q$ and let $\uu{n},\uu{m}\in\ZZ^{2}\setminus\{(0,0)\}$.
Let $X$ be random walk on $G$ starting from $(1_Q,\uu{m})$ and stopped
when exiting a ball of radius $r$ for some $r>2|\uu{n}|$. Let $e$ be
its exit point. Then 
\[
\EE(\mathcal{P}(qe)\cdot\mathbbm{1}\{\exists \uu{v}\ne \uu{n}\textrm{ s.t. }\phi(qe;\uu{v})\ne\phi(qa_{\uu{n}}e;\uu{v})\})
\le C\bigg(|\uu{n}|^{-1/4}+\frac{|\uu{n}-\uu{m}|}{|\uu{n}|}\bigg)\bigg(\frac{|\uu{n}|}{r}\bigg)^{\mu}.
\]
\end{lem}
We will use this lemma twice: first with $\uu{m}=\uu{n}$ and then with $\uu{m}$ quite close to $\uu{n}$, but not identical to it. See Lemma \ref{lem:n big} below.
\begin{proof}
We may assume without loss of generality that $|\uu{n}|$ is sufficiently
large, as for small $\uu{n}$ the lemma follows from Corollary \ref{lem:only push}.
Similarly, we may assume $|\uu{n}-\uu{m}|\le\frac{1}{5}|\uu{n}|$. This will allow
us to replace $\uu{m}$ with $\uu{n}$ in all estimates, as they have the same
order of magnitude.

Fix some $\uu{v}\ne \uu{n}$. When is the case that $\phi(qe;\uu{v})\ne\phi(qa_{\uu{n}}e;\uu{v})$?
A necessary condition is that $|\uu{n}|>K|\uu{v}|$ and that either $\beta_{\uu{v}\uu{n}}(qe)=0$
and $\beta_{\uu{v}\uu{n}}(qa_{\uu{n}}e)\ne0$ or vice versa, as the other $\beta_{\uu{v}\uu{w}}$
are identical for these two group elements. The two cases are identical,
so for concreteness let us prove the case $\beta_{\uu{v}\uu{n}}(qe)=0$
and $\beta_{\uu{v}\uu{n}}(qa_{\uu{n}}e)\ne0$. Since $|\uu{n}|>K|\uu{v}|$ in particular $\uu{n}\succ \uu{v}$.
Thus $\beta_{\uu{v}\uu{n}}(q)=\beta_{\uu{v}\uu{n}}(qa_{\uu{n}})$ as in the standard representation
of an element of $Q$ commutators are created only when multiplying
by a smaller generator. We see that $\beta_{\uu{v}\uu{n}}$ can change only
if the walk $X$ visited $\uu{v}$ at some time and added $a_{0}$ (which will multiply the $Q$ element by $a_{\uu{v}}$). In
other words, the corresponding $\ZZ^{2}$ walk $\delta$ must get
to a ball of radius $\frac{1}{K}|\uu{n}|$. 

Let $D$ be the event of Lemma \ref{lem:pre only push } with $n_{\textrm{Lemma \ref{lem:pre only push }}}=|\uu{n}|/2K$.
Namely, the event that there exist times $t<s<\tau_{r}$ such that
$|\delta(s)|<\frac{1}{K}|\delta(t)|-|\delta(t)|^{3/4}$ and such that
$|\uu{n}|/2K\le|\delta(s)|$. We apply lemma \ref{lem:pre only push } to
the random walk $X'$ starting from $(q,\uu{m})$ and then $qe$ is
exactly $X'(T'_{r})$ (where $T'_{r}$ is the stopping time of $X'$
when leaving a ball of radius $r$) so the lemma gives
\begin{equation}
\EE\Big(\mathcal{P}(qe)\mathbbm{1}\{D\}\Big)\le C\exp(-c|\uu{n}|^{1/4})\bigg(\frac{|\uu{n}|}{r}\bigg)^{\mu}\label{eq:P(ome e) U Bi}
\end{equation}
(recall that $|\uu{m}|\approx|\uu{n}|$, and that, as usual, $C$ and $c$ may
depend on $K$). 

On the other hand, assume $D$ did not occur. By the definition of $D$ applied with $t=0$ we get that for all $s<\tau_r$ such that $|\delta(s)|\ge |\uu{n}|/2K$ we have
$$|\delta(s)|\ge \frac1K|\delta(0)|-|\delta(0)|^{3/4} = \frac1K|\uu{m}|-|\uu{m}|^{3/4}>\frac1{2K}|\uu{n}|,$$
where the last inequality holds because $|\uu{m}|>\frac45|\uu{n}|$ and $|\uu{n}|$ is sufficiently large. This last inequality shows that the phrase ``such that $|\delta(s)|\ge |\uu{n}|/2K$'' was in fact redundant, and $\delta$ simply never enters $B_{|\uu{m}|/K-|\uu{m}|^{3/4}}(\uu{0})$.

But the fact
that $\delta$ did visit some $\uu{v}$ with $|\uu{v}|<\frac{1}{K}|\uu{n}|$ (after
starting from $\uu{m}$) means that it must, starting from some point in
$B(0,|\uu{n}|/K)$, say its hitting point (denote it by $\uu{w}$), exit the
ball $B(0,2|\uu{w}|)$ without going into the ball $B_{|\uu{m}|/K-|\uu{m}|^{3/4}}(\uu{0})$
  The probability for that is at
most 
\begin{align*}
C\frac{|\uu{w}|-(|\uu{m}|/K-|\uu{m}|^{3/4})}{|\uu{w}|} & \le C\frac{|\uu{n}|/K-(|\uu{m}|/K-|\uu{m}|^{3/4})}{|\uu{n}|/K}\\
& \le C\frac{|\uu{n}-\uu{m}|+|\uu{n}|^{3/4}}{|\uu{n}|}
\le C\Big(|\uu{n}|^{-1/4}+\frac{|\uu{n}-\uu{m}|}{|\uu{n}|}\Big).
\end{align*}
(This is the same escape from balls in $\ZZ^2$ estimate that we have already used several times). After exiting $B(0,2|\uu{w}|)$ it must still exit
$B_r(\uu{0})$ without ever having a $t<s$ with $|\delta(s)|<\frac{1}{K}|\delta(t)|-|\delta(t)|^{3/4}$
(the fact that we only require that when $|\delta(s)|>|n|/2K$ does
not matter, for the same reason as above, namely since the fact that the walker started from $m$ means that if $D$ did not occur, then the walk never went below $|\uu{m}|/K-|\uu{m}|^{3/4}\ge|\uu{n}|/2K$
and smaller $|\delta(t)|$ are automatically covered). By corollary
\ref{cor:Lawler}, the probability for that is at most $C(2|\uu{w}|/r)^{\mu}\approx(|\uu{n}|/r)^{\mu}$.
We get
\[
\EE\big(\mathcal{P}(qe)\cdot\mathbbm{1}\big\{\{\exists \uu{v}\textrm{ s.t. }\phi(qe;\uu{v})\ne\phi(qa_{\uu{n}}e;\uu{v})\}\setminus D\big\}\big)
\le C\bigg(|\uu{n}|^{-1/4}+\frac{|\uu{m}-\uu{n}|}{|\uu{n}|}\bigg)\bigg(\frac{|\uu{n}|}{r}\bigg)^{\mu}.
\]
With (\ref{eq:P(ome e) U Bi}), the lemma is proved.
\end{proof}
\begin{lem}
\label{lem:generator C}Let $q$, $\uu{n}$, $\uu{m}$, $X$, $r$ and $e$
be as in the previous lemma. Let $s\le r$. Then 
\[
\EE\big(\mathcal{P}(qe)|\psi(qe;s)-\psi(qa_{\uu{n}}e;s)|\big)<C(|\uu{n}-\uu{m}|^{2}+1)\bigg(\frac{|\uu{n}|}{r}\bigg)^{\mu}.
\]
Further, if $s<|\uu{n}|/4$ then
\[
\psi(qe;s)=\psi(qa_{\uu{n}}e;s).
\]
\end{lem}

\begin{proof}
The further clause of the lemma is deterministic. Indeed, $\beta_{\uu{w}\uu{v}}(qa_{\uu{n}}e)=\beta_{\uu{w}\uu{v}}(qe)$
for all $\uu{w}\prec \uu{v}\prec \uu{n}$ and these are the only ones which participate
in the calculation of $\psi$. Similarly $\alpha_{\uu{v}}(qa_{\uu{n}}e)=\alpha_{\uu{v}}(qe)$
for all $\uu{v}\ne \uu{n}$, and again, only $\alpha_{\uu{v}}$ for $|\uu{v}|\le \frac52 s$ participate
in the calculation of $\psi$. This clause is thus proved.

For the main part of the lemma we may assume $s$ is sufficiently
large as $\psi(\cdot;s)\le\frac{1}{2}s$ so $|\psi(qe;s)-\psi(qa_{\uu{n}}e;s)|\le s$
and for $s\le C$ lemma \ref{lem:generator C} follows from corollary
\ref{lem:only push}. We may also assume $|\uu{m}|<\frac{1}{2}r$, for
similar reasons. 

Denote again by $\delta$ the $\ZZ^{2}$ random
walk corresponding to $X$, which is just simple random walk on $\ZZ^{2}$ starting
from $\uu{m}$ and stopped when exiting $B_r(\uu{0})$. Let $D_{1}$ be the
event of lemma \ref{lem:pre only push } with $n_{\textrm{lemma \ref{lem:pre only push }}}=s/4$,
namely the event that there exist $t<u<\tau_{r}$ such that $|\delta(u)|<\frac{1}{K}|\delta(t)|-|\delta(t)|^{3/4}$
and $|\delta(u)|\ge s/4$. As in the previous lemma, $qe$ is exactly
the group element handled by lemma \ref{lem:pre only push }, with
the starting point being $(q,\uu{m})$. Thus we get $\EE(\mathcal{P}(qe)\cdot\mathbbm{1}\{D_{1}\})\le Ce^{-cs^{1/4}}(s/r)^{\mu}$
and hence
\begin{equation}
\EE(\mathcal{P}(qe)|\psi(qe;s)-\psi(qa_{n}e;s)|\mathbbm{1}\{D_{1}\})\le Cse^{-cs^{1/4}}\bigg(\frac{s}{r}\bigg)^{\mu}.\label{eq:D1}
\end{equation}
 Note that corollary \ref{cor:Lawler} gives that $\PP(D_{1}^{c})\le C(s/r)^{\mu}$. 

We shall prove that for each $\lambda>0$ 
\[
\EE(\mathcal{P}(qe)\cdot\mathbbm{1}\{\{|\psi(qe;s)-\psi(qa_{\uu{n}}e;s)|>\lambda+|\uu{n}-\uu{m}|\}\setminus D_{1}\}\big)<Ce^{-c\lambda}\bigg(\frac{|\uu{n}|}{r}\bigg)^{\mu}.
\]
Summing over $\lambda=1,2,\dotsc$ will then give the lemma. Since
$\psi\le\frac{1}{2}s$ we may assume that $\lambda\le s$, as otherwise
the probability is 0, but in fact we can and will assume $\lambda<\frac{1}{4}s$. 
This is allowed as the event is monotone in $\lambda$ so $\lambda\in[\frac{1}{4}s,s]$
can be estimated by $\lambda=\frac{1}{4}s-1$, paying only in the
constant $c$ in the $e^{-c\lambda}$ term.

Let $D_{2}$ be the event that $\alpha_{\uu{x}}(qe)=0$ for all $\uu{x}\ne \uu{n}$
with $|\uu{x}-\uu{m}|<\lambda$ (most events we will consider will depend on
$\lambda$, like $D_{2}$, but we will not keep that in the notation).
We will need this event only when $s<4|\uu{n}|$ so if this is not the
case we define $D_{2}=\emptyset$. We wish to show that 
\begin{equation}
\PP(D_{2}\setminus D_{1})\le C(1-c)^{\lambda}\bigg(\frac{|\uu{n}|}{r}\bigg)^{\mu}.\label{eq:D2 minus D1}
\end{equation}
As in the proof of the previous lemma, for each $\uu{x}$ visited by $\delta$,
$\alpha_{\uu{x}}$ does a lazy random walk on $\{0,1\}$ of length at least
1, so the probability that it ends at a pregiven value (0 in our case)
is $<1-c$, and conditioning on $\delta$ these events are independent
for different $\uu{x}$. Of course, $\delta$ must visit at least $\lambda$
different $\uu{x}$ before stopping (we use here that $\lambda\le\frac{1}{4}s<\frac 12 r$
and $|\uu{m}|<\frac12 r$). We get $\mathbb{P}(D_{2}\,|\,\delta)\le(1-c)^{\lambda}$.
Integrating over $\delta\not\in D_{1}$ gives $\PP(D_{2}\setminus D_{1})\le(1-c)^{\lambda}(s/r)^{\mu}$
(we use here that $D_{1}$ depends only on $\delta$ and not on all
the information in $X$, i.e.\ is measurable with respect to $\delta$). Since
$s<4|\uu{n}|$ this gives (\ref{eq:D2 minus D1}).

To continue we need another property of the corresponding random walk $\delta$. Fix some $\rho\in\NN$, $\rho\ge s-1$, and let $t_{i}$ be the times $\delta$ visited new vertices in the
strip $\rho\le|v|<\rho+1$. Namely, define 
\begin{align*}
t_{1} & \coloneqq\min\{t:\rho\le|\delta(t)|<\rho+1\}\\
t_{k} & \coloneqq\min\{t>t_{k-1}:\rho\le|\delta(t)|<\rho+1,\delta(t)\not\in\{\delta(t_{1}),\dotsc,\delta(t_{k-1})\}\}.
\end{align*}
Let $\theta>0$ be some sufficiently small absolute constant parameter
(to be chosen soon). Let $A$ be some positive parameter (for the curious, we will eventually set $A=\lambda^{2}+(\rho-|\uu{m}|)_{+}$, but this will play a role only later).
Denote 
\[
D_{3}=D_{3}(\rho)\coloneqq\{\exists k\:\textrm{ s.t. }
|\{\uu{x}\in B_\rho\setminus B_{\rho-1}:\exists t\in[t_{1},t_{k}],\delta(t)=\uu{x}\}|\le\theta k-A\}
\]
(the first few $k$ do not really participate because $\theta k-A$
is negative). Note again that $D_3$ depends only on $\delta$. Let us bound $\PP(D_3(\rho))$. After every visit to our annulus (i.e.~after every
$t_{k}$) there is positive probability that $\delta$ goes into the
open ball $B_\rho$ in constant number of steps (in fact 1 or 2 steps).
Hence $|\{t:\exists k\textrm{ s.t. }1\le t-t_{k}\le2,\rho-1\le|\delta(t)|<\rho\}|$
is bounded below by a drifted random walk on $\NN$. Every $\uu{x}$ from
the definition of $D_{3}$ corresponds to a bounded number of such
$t$ (because the $t_{k}$ count only new vertices) so the number
of $\uu{x}$-s is also bounded below by a drifted random walk on $\NN$.
It is well known and easy to see that a drifted random walk on $\NN$ has exponentially small probability to hit a line such as $\theta k-A$, if $\theta$ is smaller than the expected drift (just sum over $k$ and use Bernstein's inequality). Thus for $\theta$
sufficiently small we will have that $\PP(D_{3}(\rho))\le Ce^{-cA}$.
Fix $\theta$ to satisfy this property.

With $\PP(D_{3}(\rho))$ estimated, the next step is to estimate $\PP(D_{3}(\rho)\setminus D_{1})$.
 Consider the following two events, happening before and after $\tau_{2K\rho}$.
The event $\overline{D_{3}}$ is exactly the event $D_{3}$ before
$\tau_{2K\rho}$, while the event $\overline{D_{1}}$ is $D_{1}$
after $\tau_{2K\rho}$. Formally,
\begin{align*}
\overline{D_{3}}(\rho) & =\{\exists k\:\textrm{ s.t. }t_{k}\le\tau_{2K\rho},
  |\{\uu{x}\in B_\rho\setminus B_{\rho-1}:\exists t\in[t_{1},t_{k}],\delta(t)=\uu{x}\}|\le\theta k-A\}\\
\overline{D_{1}}(\rho) & =\{\exists s>t>\tau_{2K\rho}\textrm{ s.t. }|\delta(s)|<\tfrac{1}{K}|\delta(t)|-|\delta(t)|^{3/4}\}.
\end{align*}
We first notice that $D_{3}(\rho)\setminus D_{1}\subseteq\overline{D_{3}}(\rho)\setminus\overline{D_{1}}$.
Indeed, if $D_{1}$ did not occur then the walk cannot return to the
ball $B_{\rho+1}$ after $\tau_{2K\rho}$, if only $s$ is sufficiently
large so that $2\rho-(2K\rho)^{3/4}>\rho+1$ for all $\rho\ge s-1$.
Thus under $D_{1}^{c}$ the events $D_{3}(\rho)$ and $\overline{D_{3}}(\rho)$
are identical. Since $\overline{D_{1}}\subseteq D_{1}$ this shows
the inclusion. Hence we need only bound $\PP(\overline{D_{3}}(\rho)\setminus\overline{D_{1}}).$
By corollary \ref{cor:Lawler} (and the strong Markov property at
time $\tau_{2K\rho}$) we have
\[
\PP(\overline{D_{1}}^{c}\,|\,\delta(\tau_{2K\rho}))\le C\bigg(\frac{2K\rho}{r}\bigg)^{\mu}.
\]
Conditioning over $\delta(\tau_{2K\rho})$ makes $\overline{D_{1}}$
and $\overline{D_{3}}$ independent so we get
\[
\PP(\overline{D_{3}}(\rho)\setminus\overline{D_{1}}\,|\,\delta(\tau_{2K\rho}))\le\PP(\overline{D_{3}}(\rho)\,|\,\delta(\tau_{2K\rho}))\cdot C\bigg(\frac{2K\rho}{r}\bigg)^{\mu}.
\]
Integrating the conditioning gives
\begin{align*}
\PP(\overline{D_{3}}(\rho)\setminus\overline{D_{1}}) & \le\PP(\overline{D_{3}}(\rho))\cdot C\bigg(\frac{2K\rho}{r}\bigg)^{\mu}\le\PP(D_{3}(\rho))\cdot C\bigg(\frac{2K\rho}{r}\bigg)^{\mu}\\
 & \le Ce^{-cA}\bigg(\frac{2K\rho}{r}\bigg)^{\mu}.
\end{align*}
As already explained this implies 
\begin{equation}
\PP(D_{3}(\rho)\setminus D_{1})\le Ce^{-cA}\bigg(\frac{\rho}{r}\bigg)^{\mu}.\label{eq:D4-D1}
\end{equation}
(Note that we used our usual assumption that $C$ may depend on $K$). 

The event $D_3$ was only a tool to understand the following event. For a $\uu{v}\succ\uu{n}$, $s\le|\uu{v}|<2s$, denote by $D_4(\uu{v})$ the event
that the following 3 properties hold:
\begin{enumerate}
\item\label{i:alpha} $\alpha_{\uu{v}}(q)\ne0$.
\item\label{i:alpha near} $\alpha_{\uu{w}}(qe)=0$ for all $\uu{w}$ satisfying $|\uu{w}-\uu{v}|\le\lambda$.
\item\label{i:beta}For all $\uu{x}\prec v$, $\uu{x}\ne \uu{n}$, $\beta_{\uu{x}\uu{v}}(qe)=0$.
\end{enumerate}
Let also
\[
D_4(\rho)=\bigcup_{\mathclap{\substack{\rho\le|\uu{v}|<\rho+1\\\uu{v}\succ\uu{n}}}}D_4(\uu{v}) \qquad D_4=\bigcup_{\rho=\lfloor s\rfloor}^{\lceil 2s-1\rceil}D_4(\rho).
\]
We wish to bound the probability of $D_{4}$ (more precisely of $D_{4}\setminus D_{1}$).
Examine the event $D_{4}(\rho)\setminus D_{3}(\rho)$. We first note
that any $\uu{v}$ such that $\uu{v}\ne\delta(t_{k})$ for any $k$ do not contribute
to $D_{4}(\rho)$ since to fill both conditions \ref{i:alpha} and \ref{i:alpha near} (for the specific
case of $w=v$) it is necessary that $\delta$ visits $v$.

Examine
now the event $D_4(\delta(t_{k}))$. 
We first note that, as in the estimate of the event $D_{2}$ above,
the event \ref{i:alpha near} that $\alpha_{\uu{w}}(qe)=0$ for all $|\uu{w}-\delta(t_{k})|<\lambda$
has probability $<Ce^{-c\lambda}$. We next note that, as in the proof
of lemma \ref{lem:generator P}, for any $\uu{x}$ with $|\uu{x}|<\rho$ we
have $\uu{x}\prec\delta(t_{k})$ and hence, if $\delta$ visited $\uu{x}$ before
$t_{k}$ and if $\alpha_{\uu{v}}(q)\ne0$ then $\beta_{\uu{x},\delta(t_{k})}$
does a non-trivial lazy random walk on $\{0,1\}$ and the probability
that it hits any pregiven value is at most $1-c$ for some $c$. Conditioning
on $\delta$ these events are independent of one another, and, except
for $\uu{x}$ which also happen to satisfy $|\uu{x}-\delta(t_{k})|<\lambda$,
also independent of the event \ref{i:alpha near}. Since we assume $D_{3}(\rho)$
did not occur we know that there are at least $\theta k-A$ such $\uu{x}$.
From these we have to subtract $C\lambda^{2}$ points satisfying $|\uu{x}-\delta(t_{k})|<\lambda$
and to add to them $(\rho-1-|\uu{m}|)_{+}$ points before $t_{1}$, as
on the way from $\uu{m}$ to $t_{1}$, $\delta$ must pass at least $(\rho-1-|\uu{m}|)_{+}$
points in $B_{\rho-1}$, so they were not counted before.  So the
total number of relevant $\uu{x}$ on $\delta$ before time $t_k$ is at least 
\[
M\coloneqq\big((\theta k-A)_{+}+(\rho-1-|\uu{m}|)_{+}-\lambda^{2}\big)_{+}
\]
We get, for any $\delta\not\in D_{3}(\rho)$,
\[
\PP(D_4(\delta(t_{k}))\,|\,\delta)
\le C\exp(-c\lambda-cM).
\]
Integrating over $\delta\not\in D_{1}\cup D_{3}(\rho)$ gives
\begin{equation}
\PP(D_4(\delta(t_{k}))\setminus (D_{1}\cup D_{3}(\rho)))
\le C\exp(-c\lambda-cM)
\cdot\;(1-\PP(D_{1}\cup D_{3}(\rho))).\label{eq:tm - D1 U D4}
\end{equation}
The second term we will estimate simply by 
\[
1-\PP(D_{1}\cup D_{3}(\rho))\le1-\PP(D_{1})\le C\bigg(\frac{s}{r}\bigg)^{\mu}.
\]
We now fix $A=\lambda^{2}+(\rho-|\uu{m}|)_{+}$ (up until this
point the value of $A$ played no role).
Insert this estimate into (\ref{eq:tm - D1 U D4}) and sum over $k$.
We get
\begin{align*}
\lefteqn{\PP(D_{4}(\rho)\setminus(D_{3}(\rho)\cup D_{1}))}\qquad &\\
&\le C\Big(\frac sr\Big)^\mu 
\sum_{k=1}^\infty \exp\left(-c\lambda-c\big((\theta k-(\lambda^{2}+(\rho-|\uu{m}|)_{+}))_{+}+(\rho-1-|\uu{m}|)_{+}-\lambda^{2}\big)_{+}\right)\\
&\le C\Big(\frac{s}{r}\Big)^{\mu}(\lambda^{2}+(\rho-|\uu{m}|)_{+})\exp(-c\lambda-c(\rho-|\uu{m}|-\lambda^{2})_{+}).
\end{align*}
(Here and below the $c$ and $C$ may depend on $\theta$ --- we
remind that $\theta$ is an absolute constant whose value has already
been fixed). Since 
\[
\PP((D_{4}(\rho)\cap D_{3}(\rho))\setminus D_{1})\le\PP(D_{3}(\rho)\setminus D_{1})\stackrel{\textrm{(\ref{eq:D4-D1})}}{\le}C\exp(-c\lambda^{2}-c(\rho-|\uu{m}|)_{+})\Big(\frac{\rho}{r}\Big)^{\mu}
\]
which is smaller we get
\[
\PP(D_{4}(\rho)\setminus D_{1})\le C(\lambda^{2}+(\rho-|\uu{m}|)_{+})\exp(-c(\lambda+(\rho-|\uu{m}|-\lambda^{2})_{+}))\Big(\frac{\rho}{r}\Big)^{\mu}.
\]
We need to sum this over $\rho\ge\max\{\lfloor s\rfloor,|\uu{n}|-1\}$, but
let us simply sum this over $\rho\ge|\uu{n}|-1$ which will give an upper
bound. We get 
\begin{equation}
\PP(D_{4}\setminus D_{1})\le C(|\uu{n}-\uu{m}|+1)e^{-c\lambda}\bigg(\frac{|\uu{n}|}{r}\bigg)^{\mu}.\label{eq:D3 minus D1}
\end{equation}
Thus $D_4$ is also an atypical event. 

The connection between $D_{2}$, $D_{4}$ and $\psi$ is the deterministic
claim that
\begin{equation}
\neg(D_{2}\cup D_{4})\implies|\psi(qe;s)-\psi(qa_{\uu{n}}e;s)|\le\lambda+|\uu{n}-\uu{m}|.\label{eq:not D2 U D3}
\end{equation}
To see (\ref{eq:not D2 U D3}), let us rewrite $\psi$ as
\begin{align*}
\psi(g;s) & =\max_{s\le|\uu{v}|<2s}R(g;\uu{v})\\
R(g;\uu{v}) & \coloneqq\mathbbm{1}\{\exists \uu{w}\prec \uu{v}:\beta_{\uu{w}\uu{v}}(g)\ne0\}R'(g;\uu{v})\\
R'(g;\uu{v}) & \coloneqq\min\big\{\tfrac{1}{2}s,\min\{|\uu{x}-\uu{v}|:\alpha_{\uu{x}}(g)\ne0\}\big\}.
\end{align*}
It is straightforward to check that this is equivalent to (\ref{eq:def Psi}),
so we skip a formal proof of the equivalence and return to the proof
of (\ref{eq:not D2 U D3}). Assume neither $D_{2}$ nor $D_{4}$ occurred.
Let $\uu{v}$ be a point of $B_{2s}(\uu{0})\setminus B_s(\uu{0})$. We first claim that if $D_2$ did not occur then
\begin{equation}\label{eq:D2 Rp}
  |R'(qe;\uu{v})-R'(qa_{\uu{n}}e;\uu{v})|\le\lambda+|\uu{n}-\uu{m}|
\end{equation}
Indeed, $R'$ depends only on $\alpha$, and $\alpha(qe)$ and
$\alpha(qa_{\uu{n}}e)$ differ only at $\uu{n}$. 
Because $D_{2}$ did not occur, $\alpha_{\uu{n}}$ cannot
change the size of any $\alpha$-free ball by more than $|\uu{m}-\uu{n}|+\lambda$,
as there exists some $\uu{x}\ne \uu{n}$ with $|\uu{x}-\uu{m}|<\lambda$ and $\alpha_{\uu{x}}(qe)\ne0$. This shows (\ref{eq:D2 Rp}), with one additional remark.
Recall that we defined $D_{2}=\emptyset$ always when $s\ge 4|\uu{n}|$. But (\ref{eq:D2 Rp}) holds also in this case, because if $s\ge4|\uu{n}|$ then the restriction $R'(g;\uu{v})\le\frac{1}{2}s$ 
means that $\alpha_{\uu{n}}$ is not even checked, and the left hand side of (\ref{eq:D2 Rp}) is zero.


We continue from $R'$ to $R$ and for this we note that $qe$ and $qa_{\uu{n}}e$ differ only in $\beta_{\uu{n}\uu{v}}$
for $\uu{v}\succ \uu{n}$ such that $\alpha_{\uu{v}}(q)\ne0$ and in $\beta_{\uu{v}\uu{n}}$
for $\uu{v}\prec \uu{n}$. 
We need to distinguish
between the cases $\uu{v}=\uu{n}$ and $\uu{v}\succ \uu{n}$ ($\uu{v}\prec \uu{n}$ is not relevant
since $R(g;\uu{v})$ does not consider $\beta_{\uu{v}\uu{n}}$ at all). In the case
$\uu{v}=\uu{n}$ we must have $s\le|\uu{n}|<2s$ and hence the event $\neg D_{2}$ promises
us that $R'(qe;\uu{n})\le\lambda+|\uu{n}-\uu{m}|$ and ditto for $R'(qa_{\uu{n}}e;\uu{n})$.
Thus, regardless of the status of the $\beta$ we always have 
\begin{equation}
|R(qe;\uu{v})-R(qa_{\uu{n}}e;\uu{v})|\le\lambda+|\uu{n}-\uu{m}|.\label{eq:R ome e v R ome a e v}
\end{equation}
Assume therefore that $\uu{v}\succ \uu{n}$. What is necessary to have $R(qe;\uu{v})\ne R(qa_{\uu{n}}e;\uu{v})$?
We must have $\alpha_{\uu{v}}(q)\ne0$ since otherwise $\beta_{\uu{n}\uu{v}}(qe)=\beta_{\uu{n}\uu{v}}(qa_{\uu{n}}e)$.
Further, we must have that all $\beta_{\uu{x}\uu{v}}(qe)=0$ for all $\uu{n}\ne \uu{x}\prec \uu{v}$,
since if even one of them is not 0, the value of $\beta_{\uu{n}\uu{v}}(qe)$
makes no difference. Comparing with the three properties in the definition
of $D_{4}$ we see that $\alpha_{\uu{v}}(q)\ne0$ is exactly property \ref{i:alpha},
while $\beta_{\uu{x}\uu{v}}(qe)=0$ for all $\uu{n}\ne \uu{x}\prec \uu{v}$ is exactly property \ref{i:beta}. Since we are not in $D_{4}$, properties \ref{i:alpha} and \ref{i:beta} imply the negation
of property \ref{i:alpha near}. This means that, again, $R'(qe;\uu{v}),R'(qa_{\uu{n}}e;\uu{v})\le\lambda$
and again that implies (\ref{eq:R ome e v R ome a e v}), regardless
of the $\beta$ (in fact, the $|\uu{n}-\uu{m}|$ is not needed, the right-hand
side of (\ref{eq:R ome e v R ome a e v}) is simply bounded by $\lambda$).
We have thus shown that (\ref{eq:R ome e v R ome a e v}) holds in
all cases. But since $\psi$ is defined as the maximum of the $R$,
we also get $|\psi(qe;s)-\psi(qa_{\uu{n}}e;s)|\le\lambda+|\uu{n}-\uu{m}|$. This
shows (\ref{eq:not D2 U D3}).

Let us wrap it up. Denote 
\[
Z\coloneqq\mathcal{P}(qe)\cdot\mathbbm{1}\{\{|\psi(qe;s)-\psi(qa_{\uu{n}}e;s)|>\lambda+|\uu{n}-\uu{m}|\}\setminus D_{1}\}.
\]
Then
\begin{align*}
\EE(Z) & =\EE(Z\cdot\mathbbm{1}\{D_{2}\})+\EE(Z\cdot\mathbbm{1}\{D_{4}\setminus D_{2}\})+\EE(Z\cdot\mathbbm{1}\{(D_{2}\cup D_{4})^{c}\})\\
 & \le\PP(D_{2}\setminus D_{1})+\PP(D_{4}\setminus D_{1})+\EE(Z\cdot\mathbbm{1}\{(D_{2}\cup D_{4})^{c}\})\\
 & \le Ce^{-c\lambda}\bigg(\frac{|\uu{n}|}{r}\bigg)^{\mu}+C(|\uu{n}-\uu{m}|+1)e^{-c\lambda}\bigg(\frac{|\uu{n}|}{r}\bigg)^{\mu}+0
\end{align*}
where the first inequality follows because $\mathcal{P}\le1$ and the
last inequality follows from estimating $D_{2}\setminus D_{1}$ by
(\ref{eq:D2 minus D1}), $D_{4}\setminus D_{1}$ by (\ref{eq:D3 minus D1})
and $(D_{2}\cup D_{4})^{c}$ by (\ref{eq:not D2 U D3}). Summing this
over $\lambda$ gives
\[
\EE(\mathcal{P}(qe)\cdot|\psi(qe;s)-\psi(qa_{\uu{n}}e;s)|\cdot\mathbbm{1}\{D_{1}^{c}\})\le C(|\uu{n}-\uu{m}|^{2}+1)\bigg(\frac{|\uu{n}|}{r}\bigg)^{\mu}.
\]
Together with (\ref{eq:D1}) and $s\ge|\uu{n}|/4$ we get
\[
\EE(\mathcal{P}(qe)\cdot|\psi(qe;s)-\psi(qa_{\uu{n}}e;s)|)\le C(|\uu{n}-\uu{m}|^{2}+1)\bigg(\frac{|\uu{n}|}{r}\bigg)^{\mu}.
\]
The lemma is thus proved. 
\end{proof}
\begin{lem}
\label{lem:an grad small}For all $q\in Q$ and $\uu{n},\uu{m}\in\ZZ^{2}$ we
have $|h(q,\uu{m})-h(qa_{n},\uu{m})|<C(|\uu{n}-\uu{m}|^{2}+1)|\uu{n}|^{\mu-1/4}$.
\end{lem}
Here and throughout we use $h(q,\uu{m})$ as shorthand for the more correct $h((q,\uu{m}))$.
\begin{proof}
Let $r=r_{k}$ be sufficiently large (recall that $r_{k}$ is the
subsequence from the definition of $h$, (\ref{eq:def h})). Consider
\[
H\coloneqq r^{\mu}\mathbb{E}^{(q,\uu{m})}(\mathcal{P}(X(T_{r}))\mathcal{C}(X(T_{r})))\qquad
H'\coloneqq r^{\mu}\mathbb{E}^{(qa_{\uu{n}},\uu{m})}(\mathcal{P}(X(T_{r}))\mathcal{C}(X(T_{r})))
\]
where $X$ is random walk on $G$ and $T_{r}$ is the stopping time
at $r$ as in (\ref{eq:def stop time}). Examining the definition
we see that, $X(T_{r})$ is equal to either $qe$ or to $qa_{\uu{n}}e$,
depending on whether we have started the random walk from $(q,\uu{m})$ or
from $(qa_{\uu{n}},m)$ respectively. Here $e$ is the terminal point of a
random walk on $G$ starting from $(1_Q,\uu{m})$ and stopped when its corresponding $\ZZ^2$ walk exits a disc of
radius $r$. Thus we are in the situation of lemmas \ref{lem:generator P}
and \ref{lem:generator C} and we get 
\begin{align}
  \EE(\mathcal{P}(qe)\cdot\mathbbm{1}\{\exists \uu{v}\ne \uu{n}:\phi(qe;\uu{v})\ne\phi(qa_{\uu{n}}e;\uu{v})\})
  & <C(|\uu{n}-\uu{m}|^{2}+1)|\uu{n}|^{-1/4}\Big(\frac{|\uu{n}|}{r}\Big)^{\mu},\label{eq:P |phi - phi| again}\\
\EE\big(\mathcal{P}(qe)|\psi(qe;s)-\psi(qa_{\uu{n}}e;s)|\big) & <C(|\uu{n}-\uu{m}|^{2}+1)\Big(\frac{|\uu{n}|}{r}\Big)^{\mu}.\label{eq:P |psi - psi| again}
\end{align}
(Note that (\ref{eq:P |phi - phi| again}) is a little worse than
what lemma \ref{lem:generator P} gives). We now write
\begin{align}
|H-H'| & =r^{\mu}|\mathbb{E}(\mathcal{P}(qe)\mathcal{C}(qe)-\mathcal{P}(qa_{\uu{n}}e)\mathcal{C}(qa_{\uu{n}}e))|\nonumber \\
 & \le r^{\mu}\big(\mathbb{\EE}(\mathcal{P}(qe)|\mathcal{C}(qe)-\mathcal{C}(qa_{\uu{n}}e)|)\nonumber \\
 & \qquad+\;\EE(\mathcal{C}(qa_{\uu{n}}e)|\mathcal{P}(qe)-\mathcal{P}(qa_{\uu{n}}e)|)\big)\label{eq:H disc deriv}
\end{align}
We start with the second term, for which we simply drop the $\mathcal{C}$
term as it is smaller than 1, leaving us with estimating $\EE(|\mathcal{P}(qe)-\mathcal{P}(qa_{\uu{n}}e)|)$.
Denote 
\begin{align*}
\Delta & \coloneqq|\mathcal{P}(qe)-\mathcal{P}(qa_{\uu{n}}e)|\\
D & \coloneqq\{\exists \uu{v}\ne \uu{n}:\phi(qe;\uu{v})\ne\phi(qa_{\uu{n}}e;\uu{v})\}\\
\EE(\Delta) & =\EE(\Delta\mathbbm{1}\{D\})+\EE(\Delta\mathbbm{1}\{D^{c}\})\eqqcolon I+II.
\end{align*}
For the term $I$ we have $I\le C(|\uu{n}-\uu{m}|^{2}+1)|\uu{n}|^{-1/4}(|\uu{n}|/r)^{\mu}$
by (\ref{eq:P |phi - phi| again}). As for the term $II$, if $D$
did not occur then $\mathcal{P}(qe)$ and $\mathcal{P}(qa_{\uu{n}}e)$
could differ by at most the term corresponding to $\uu{v}=\uu{n}$ (recall the definition of $\mathcal{P}$, (\ref{eq:def push})). Thus
\begin{align*}
II & \le\EE\bigg(\mathcal{P}(qe)\cdot\max\bigg\{\frac{1}{\sqrt{|\uu{n}|+2}},\bigg(1-\frac{1}{\sqrt{|\uu{n}|+2}}\bigg)^{-1}-1\bigg\}\bigg)\\
 & \le C|\uu{n}|^{-1/2}\bigg(\frac{|\uu{n}|}{r}\bigg)^{\mu},
\end{align*}
where in the second inequality we used corollary \ref{lem:only push}.
Summing the estimates for $I$ and $II$ we get $\EE(\Delta)\le C(|\uu{n}-\uu{m}|^{2}+1)|\uu{n}|^{-1/4}\brmul(|\uu{n}|/r)^{\mu}$
so the second term in (\ref{eq:H disc deriv}) is bounded by $C(|\uu{n}-\uu{m}|^{2}+1)|\uu{n}|^{\mu-1/4}$,
as needed.

For the first term in (\ref{eq:H disc deriv}) we recall that $\mathcal{C}$
is defined (\ref{eq:def connect}) as a product and ``discretely differentiate''
it to get
\begin{align*}
\mathcal{C}(qe)-\mathcal{C}(qa_{\uu{n}}e) & =\sum_{i=1}^{\infty}\bigg(\prod_{j=i+1}^{\infty}\bigg(1-\frac{1}{2^{j/2}}\bigg)^{\psi(qe;2^{j})}\bigg)\\
 & \cdot\;\bigg(\bigg(1-\frac{1}{2^{i/2}}\bigg)^{\psi(qe;2^{i})}-\bigg(1-\frac{1}{2^{i/2}}\bigg)^{\psi(qa_{\uu{n}}e;2^{i})}\bigg)\\
 & \cdot\;\bigg(\prod_{j=1}^{i-1}\bigg(1-\frac{1}{2^{j/2}}\bigg)^{\psi(qa_{n}e;2^{j})}\bigg).
\end{align*}
The two products we simply drop, as they are smaller than 1, and the
middle term we estimate by $1-e^{-x}\le x$, which holds for all $x$.
We get
\[
|\mathcal{C}(qe)-\mathcal{C}(qa_{\uu{n}}e)|\le C\sum_{i=1}^{\infty}2^{-i/2}|\psi(qe;2^{i})-\psi(qa_{\uu{n}}e;2^{i})|.
\]
The further clause of lemma \ref{lem:generator C} says that these
terms are 0 whenever $2^{i}<|\uu{n}|/4$ so we can write
\[
|\mathcal{C}(qe)-\mathcal{C}(qa_{\uu{n}}e)|\le C\sum_{i=\lceil\log_{2}|\uu{n}|/4\rceil}^{\infty}2^{-i/2}|\psi(qe;2^{i})-\psi(qa_{\uu{n}}e;2^{i})|.
\]
Multiplying by $\mathcal{P}(qe)$, integrating and using (\ref{eq:P |psi - psi| again})
gives
\begin{align*}
  \EE(\mathcal{P}(qe)|\mathcal{C}(qe)-\mathcal{C}(qa_{\uu{n}}e)|) &
  \le C\sum_{i=\lceil\log_{2}|\uu{n}|/4\rceil}^{\infty}2^{-i/2}\cdot(|\uu{n}-\uu{m}|^{2}+1)\bigg(\frac{|\uu{n}|}{r}\bigg)^{\mu}\\
 & \le C(|\uu{n}-\uu{m}|^{2}+1)|\uu{n}|^{-1/2}\bigg(\frac{|\uu{n}|}{r}\bigg)^{\mu}
\end{align*}
so the first term in (\ref{eq:H disc deriv}) is bounded by $C(|\uu{n}-\uu{m}|^2+1)|\uu{n}|^{\mu-1/2}$,
which is stronger than what was needed. Summing gives
\[
|H-H'|\le C(|\uu{n}-\uu{m}|^{2}+1)|\uu{n}|^{\mu-1/4}.
\]
Taking the limit $k\to\infty$ (recall that we worked throughout with
$r=r_{k}$ for some $k$ where $(r_{k})$ is the subsequence from
the definition of $h$ (\ref{eq:def h})) proves the lemma.
\end{proof}
\begin{lem}
\label{lem:n big}For any $\uu{n}\in\ZZ^{2}$ and $q\in Q$, $|\nabla h(q,\uu{n})|\le C|\uu{n}|^{\mu-1/24}$.
\end{lem}

\begin{proof}
To estimate the gradient we need to consider two types of neighbours
of $(q,\uu{n})$. The first is $(q,\uu{n})a_{0}=(qa_{\uu{n}},\uu{n})$ and the second is $(q,\uu{n}+\uu{e})$ for
$\uu{e}$ being an element of the standard basis of $\ZZ^{2}$. The first
follows immediately from lemma \ref{lem:an grad small} with $\uu{m}=\uu{n}$,
so we focus on the second.

Let $\ell\le|\uu{n}|$ be some parameter to be chosen later. Consider two
random walkers in $\ZZ^{2}$ starting from $\uu{n}$ and $\uu{n}+\uu{e}$. Stop both
walkers when exiting the disc $B_\ell(\uu{n})$. It is well-known
that the walkers can be coupled so that they reach the same point
with probability $1-O(1/\ell)$ (e.g.~one can use the ``couple each coordinate independently'' method, see e.g.~\cite[Lemma 5.9]{LevinePeres})

Returning to $G$, let $X_{1}$ and $X_{2}$ be two walkers on $G$
starting from $(q,\uu{n})$ and $(q,\uu{n}+\uu{e})$. Let $T_{i}$ be the first time the projection of $X_{i}$ to $\ZZ^2$ left the disc $B_\ell(\uu{n})$. Couple their $\ZZ^{2}$ projections as
above, and let $D_{1}$ be the event that the walkers did not couple
by the exit time. Let $D_{2}$ be the event $\{T_{1}\ge\ell^{3}\text{ or }T_{2}\ge\ell^{3}\}$.
Well-known estimates for two dimensional random walk give that $\PP(D_{2})\le Ce^{-c\ell}$.
Let $D\coloneqq D_{1}\cup D_{2}$. With this notation we write $\tau_i=\min(T_i,\ell^3)$ and then 
\begin{align*}
|h(q,\uu{n})-h(q,\uu{n}+\uu{e}))| & =|\EE(h(X_{1}(\tau_{1}))-h(X_{2}(\tau_{2}))|\\
 & \le\EE|h(X_{1}(\tau_{1}))-h(X_{2}(\tau_{2}))|\\
 & =\EE(\mathbbm{1}\{D\}\cdot|h(X_{1}(\tau_{1}))-h(X_{2}(\tau_{2}))|)\\
 & \qquad+\;\EE(\mathbbm{1}\{D^{c}\}|h(X_{1}(\tau_{1}))-h(X_{2}(\tau_{2}))|)\\
 & \eqqcolon I+II.
\end{align*}
The term $I$ we estimate by the fact that $D$ is atypical,
\[
I\le\PP(D)\max_{g}h(g)\le\frac{C}{\ell}|\uu{n}|^{\mu}
\]
where the maximum is over all $g\in G$ which are possible values for $X_i(\tau_i)$. In particular, their $\ZZ^2$ coordinate is a possible
exit point from $B_\ell(\uu{n})$ (for $D_{1}$) or inside $B_\ell(\uu{n})$ (for $D_2$). The second inequality comes
from $\ell\le |\uu{n}|$ (so $|v|\le2|\uu{n}|$) and the fact that $h(q,\uu{v})\le C|\uu{v}|^{\mu}$
for all $\uu{v}\in\ZZ^{2}$ and all $q\in Q$ (Corollary \ref{cor:h < n^eta}). 

As for the term $II$, we note that under $D^{c}$ we have that 
\[
X_{i}(\tau_{i})=(qa_{\uu{v}_{1,i}}a_{\uu{v}_{2,i}}\dotsb a_{\uu{v}_{k_{i},i}},\uu{m})
\]
where $\uu{v}_{j,i}\in B_\ell(\uu{n})$. The point is that $\uu{m}$ does not depend
on $i$ (because $D_{1}$ did not occur) and the $k_{i}\le\ell^{3}$
(because $D_{2}$ did not occur). Hence we may apply lemma \ref{lem:an grad small}
repeatedly, with the same $\uu{m}$ as here, with $q_{\textrm{lemma \ref{lem:an grad small}}}=qa_{\uu{v}_{1,i}}\dotsb a_{\uu{v}_{j-1,i}}$
and with $\uu{n}_{\textrm{lemma \ref{lem:an grad small}}}=\uu{v}_{j,i}$ to
get
\[
h(X_{1}(\tau_{1}))=h(q,\uu{m})+O(\ell^{3}\cdot\ell^{2}|\uu{n}|^{\mu-1/4})=h(X_{2}(\tau_{2}))+O(\ell^{3}\cdot\ell^{2}|\uu{n}|^{\mu-1/4}).
\]
(The $\ell^{3}$ term comes from the fact that $k_{i}\le\ell^{3}$
while the second $\ell^{2}$ term bounds the $|\uu{n}-\uu{m}|^{2}$ term in
lemma \ref{lem:an grad small}). This gives
\[
II\le C\ell^{5}|\uu{n}|^{\mu-1/4}.
\]
Choosing $\ell=|\uu{n}|^{1/24}$ now gives
\[
|h(q,\uu{n})-h(q,\uu{n}+\uu{e})|\le I+II\le C|\uu{n}|^{\mu-1/24},
\]
proving the lemma.
\end{proof}
\begin{lem}
\label{lem:n small}For any $q\in Q$ and $\uu{n}\in\ZZ^{2}$ with $|\uu{n}|<\log^{2}(|q|)$
we have $|\nabla h(q,\uu{n})|\le C/\log^{3/4}(|q|)$, where $|q|$ is the
distance of $q$ from the identity in the word metric of $G$.
\end{lem}

\begin{proof}
We may and will assume that $|q|$ is sufficiently large, as otherwise
the claim follows from the fact that $h(q,\uu{n})\le C|\uu{n}|^{\mu}$.

Let $\ell>1$ be the minimal such that $\alpha_{\uu{v}}(q)=0$ for all
$|\uu{v}|>\ell$ and $\beta_{\uu{v}\uu{w}}(q)=0$ for all $\uu{v}$ and $\uu{w}$ such that
$\max\{|\uu{v}|,|\uu{w}|\}>\ell$. It is straightforward to check that $|q|<C\ell^{5}$
(there are $\le C\ell^{2}$ points in $B_\ell(\uu{0})$, so $\le C\ell^{4}$
couples $(\uu{v},\uu{w})$ and the commutator $[a_{\uu{v}},a_{\uu{w}}]$ can be generated by a
word of length $\le C\ell$). The proof divides into two cases corresponding
to $\alpha$ and $\beta$. But before we need some of the same notations
we always use here.

Let $(r_{k})$ be the sequence from the definition of $h$ (\ref{eq:def h}).
Fix some $k$ for the rest of the proof and denote for brevity $r=r_{k}$.
Assume $k$ is sufficiently large so that $r>2\ell$. Let $X$ be random
walk on $G$ starting from $(q,\uu{n})$ and let $T_{r}$ be the time its $\ZZ^2$ projection exits $B_r(\uu{0})$. Let $\delta$ be the $\ZZ^{2}$ random walk corresponding to $X$. 

We start with the case that there exists some $\uu{w}$ with $\frac{1}{2}\ell<|\uu{w}|\le\ell$
such that $\alpha_{\uu{w}}(q)\ne0$. In this case, let $D_{1}$ be the
event of lemma \ref{lem:pre only push } with $n_{\textrm{lemma \ref{lem:pre only push }}}=\ell$,
namely the event that there exist $t<s<\tau_{r}$ such that $|\delta(s)|<\frac{1}{K}|\delta(t)|-|\delta(t)|^{3/4}$
and $|\delta(s)|\ge\ell$. Lemma \ref{lem:pre only push } gives that
\[
\EE(\mathcal{P}(X(T_{r}))\cdot\mathbbm{1}\{D_{1}\})\le Ce^{-c\ell^{1/4}}\bigg(\frac{\ell}{r}\bigg)^{\mu}.
\]
Note that Corollary \ref{cor:Lawler} gives that $\PP(D_{1}^{c})\le C(\ell/r)^{\mu}$. 

Consider now $\phi(g;\uu{v})$ for some $|\uu{v}|$ with $\ell/4K<|\uu{v}|<\ell/2K$.
If $\delta$ passes through $\uu{v}$ before going through $\uu{w}$, then $\beta_{\uu{v}\uu{w}}(X(T_{r}))$
has probability at least $c$ to be non-zero, from the usual argument
($\alpha_{\uu{w}}(q)\ne0$ so it is also non-zero when $\delta$ passes
through $\uu{v}$ for the first time and then the fact that $X$ may or
may not have added an $a_{0}$ at that moment makes the distribution
of $\beta_{\uu{v}\uu{w}}(X(T_{r}))$ non-trivial, even if conditioned on $\delta$). Further, conditioning on $\delta$ all these events are independent.
Now, since we assume $|\uu{n}|<\log^{2}|q|$ and since $\ell>|q|^{1/5}$
then for $|q|$ sufficiently large we will have that $|\uu{n}|<\ell/4K$
and then $\delta$ must pass through at least $\ell/4K$ different
$\uu{v}$ in the annulus $\ell/4K<|\uu{v}|<\ell/2K$ before hitting $\uu{w}$ for
the first time. This means that with probability $1-Ce^{-c\ell}$
there are at least $c\ell$ different values of $\uu{v}$ for which $\beta_{\uu{v}\uu{w}}(X(T_{r}))\ne0$.
Denote this event by $D_{2}$. Then 
\begin{align*}
\EE(\mathcal{P}(X(T_{r}))\mathbbm{1}\{D_{1}^{c}\}) & \le\EE(\mathcal{P}(X(T_{r}))\mathbbm{1}\{D_{2}\setminus D_{1}\})+\PP((D_{2}\cup D_{1})^{c})\\
 & \le\bigg(1-\frac{1}{\sqrt{l/2K+2}}\bigg)^{c\ell}\PP(D_{1}^{c})+Ce^{-c\ell}\bigg(\frac{\ell}{r}\bigg)^{\mu}\\
 & \le Ce^{-c\ell^{1/2}}r^{-\mu}
\end{align*}
where the first inequality is because $\mathcal{P}\le1$. The second
inequality estimates that under $D_{2}$ we have $\mathcal{P}\le(1-1/\sqrt{l/2K+2})^{c\ell}$
just because of the $c\ell$ different values of $\uu{v}$ in the annulus
$\ell/4K<|\uu{v}|<\ell/2K$ for which $\beta_{\uu{v}\uu{w}}(X(T_{r}))\ne0$. As for
the estimate of $\PP((D_{2}\cup D_{1})^{c})$, it follows because
$\PP(D_{2}^{c}\,|\,\delta)\le Ce^{-cl}$ and $D_{1}$ is an event
depending only on $\delta$ (``measurable in $\delta$'').

To finish the ``$\alpha$'' case, note that $\mathcal{C}\le1$ so we
get
\[
r^{\mu}\EE^{qn}(\mathcal{P}(X(T_{r}))\mathcal{C}(X(T_{r})))\le Ce^{-c\ell^{1/2}}.
\]
Taking $k\to\infty$ (recall that $r$ was a shorthand for $r_{k}$)
gives $h(q,\uu{n})\le Ce^{-c\ell^{1/2}}$. Since the condition we were assuming,
that there exists a $w$ with $\frac{1}{2}\ell<|\uu{w}|\le\ell$ with $\alpha_{\uu{w}}(q)\ne0$,
certainly holds for all the neighbours of $(q,\uu{n})$, we also get the same
estimate for $\nabla h$. Hence $|\nabla h(q,\uu{n})|\le Ce^{-c\ell^{1/2}}\le Ce^{-c|q|^{1/10}}$,
which is far stronger than what we promised to prove. This case is
thus concluded.

We move to the case that for all $\uu{w}$ with $\frac{1}{2}\ell<|\uu{w}|\le\ell$
we have $\alpha_{\uu{w}}(q)=0$. In this case, by the definition of $\ell$,
there must exist some $\uu{v}\prec \uu{w}$ with $|\uu{w}|=\ell$ such that $\beta_{\uu{v}\uu{w}}(q)\ne0$.
Let $s$ be a power of 2 such that $s\le|\uu{w}|<2s$. Let $D_{1}$ be
the event of lemma \ref{lem:pre only push } with $n_{\textrm{lemma \ref{lem:pre only push }}}=\log^{5}(\ell)$.
Namely, we take $D_{1}$ to be the event that there exist $t<u<\tau_{r}$
such that $|\delta(u)|<\frac{1}{K}|\delta(t)|-|\delta(t)|^{3/4}$
and $|\delta(u)|\ge\log^{5}(\ell)$ (no relation between the $D_{1}$
and $D_{2}$ in this part of the proof and in the previous). Lemma
\ref{lem:pre only push } gives that 
\begin{equation}
\EE(\mathcal{P}(X(T_{r}))\cdot\mathbbm{1}\{D_{1}\})\le Ce^{-c\log^{5/4}(\ell)}\bigg(\frac{\ell}{r}\bigg)^{\mu}\label{eq:small n D1}
\end{equation}
Next let $D_{2}$ be the event that $\delta$ did not enter the ball
$B_{\ell^{3/4}}(\uu{w})$. Under $D_{2}$ we have that $\psi(X(T_{r});s)\ge\ell^{3/4}$
because the point $\uu{w}$ satisfies the requirements from the definition
of $\psi$ (\ref{eq:def Psi}) namely, $\beta_{\uu{v}\uu{w}}(X(T_{r}))\ne0$
for some $\uu{v}\prec \uu{w}$ and for all $\uu{x}$ such that $|\uu{x}-\uu{w}|<\ell^{3/4}$
we have that $\alpha_{\uu{x}}(X(T_{r}))=0$. Both properties are easy to
check. $\alpha_{\uu{x}}(q,\uu{n})=0$ because we are in the case that $\alpha_{\uu{x}}(q)=0$
for all $\uu{x}$ with $|\uu{x}|>\frac{1}{2}\ell$, which covers the ball $B_{\ell^{3/4}}(\uu{w})$
for $\ell$ large enough (which follows because $|\ell|>c|q|^{1/5}$
and we assumed that $|q|$ is sufficiently large). As for $\beta$
by definition we have that $\beta_{\uu{v}\uu{w}}(q)\ne0$. However, $\beta_{\uu{v}\uu{w}}$
can only change if an $a_{\uu{v}}$ was added while $\alpha_{\uu{w}}\ne0$.
But $\alpha_{w}(X(t))=0$ for all $t$, because it was zero when the
walk started (at $(q,\uu{n})$) and the walk never entered the ball $B_{\ell^{3/4}}(\uu{w})$,
much less reached $\uu{w}$ itself. Thus under $D_{2}$ indeed $\psi(X(T_{r});s)\ge\ell^{3/4}$
and we conclude that 
\[
\mathcal{C}(X(T_{r}))\le Ce^{-c\ell^{1/4}}.
\]
Since $\PP(D_{1}^{c})\le C(\log^{5}(\ell)/r)^{\mu}$ and $\mathcal{P}\le1$
we get
\begin{equation}
\EE(\mathcal{P}(X(T_{r}))\mathcal{C}(X(T_{r}))\mathbbm{1}\{D_{2}\setminus D_{1}\})\le Ce^{-c\ell^{1/4}}\bigg(\frac{\log^{5}(\ell)}{r}\bigg)^{\mu}.\label{small n D2}
\end{equation}
Finally, let us estimate $\PP((D_{2}\cup D_{1})^{c})$. This is pure
$\ZZ^{2}$ question. We ``break'' $D_{1}^{c}$ to the parts before $\tau_{s/2}$
and after $\tau_{4sK}$ (the exit times from the disks $B_{s/2}$ and $B_{4sK}$, respectively). Formally, define $D_{11}$ to be the event
that there exist $t<u<\tau_{s/2}$ such that $|\delta(u)|<\frac{1}{K}|\delta(t)|-|\delta(t)|^{3/4}$
and $|\delta(u)|\ge\log^{5}(\ell)$. Define $D_{12}$ to be the event that
there exists $\tau_{4sK}<t<u<\tau_{r}$ such that $|\delta(u)|<\frac{1}{K}|\delta(t)|-|\delta(t)|^{3/4}$
and $|\delta(u)|\ge\log^{5}(\ell)$. Finally define $\overline{D_{2}}$ to
be the event that $\delta$ did not visit the ball $B_{\ell^{3/4}}(\uu{w})$
between $\tau_{s/2}$ and $\tau_{4sK}$. We now claim that 
\begin{equation}
D_{1}^{c}\cap D_{2}^{c}\subseteq D_{11}^{c}\cap\overline{D_{2}}^{c}\cap D_{12}^{c}.\label{eq:n small D1 D2 D11 D12}
\end{equation}
To see (\ref{eq:n small D1 D2 D11 D12}) first note that $D_{1}^{c}\subseteq D_{11}^{c}\cap D_{12}^{c}$
by definition. As for $D_{2}$, we note under $D_{1}^{c}$ we in fact
have $D_{2}=\overline{D_{2}}$ because after $\tau_{4sK}$, if $D_{1}$
did not occur, then the walker can not return to $4s-|4sK|^{3/4}$
and then (for $\ell$ sufficiently large) cannot enter $B_{\ell^{3/4}}(\uu{w})$.
This shows (\ref{eq:n small D1 D2 D11 D12}).

We now write 
\begin{align}
\PP(D_{11}^{c}\cap\overline{D_{2}}^{c}\cap D_{12}^{c}) & \stackrel{(*)}{=}\EE\PP(D_{11}^{c}\cap\overline{D_{2}}^{c}\cap D_{12}^{c}\,|\,\delta(\tau_{4sK}))\nonumber \\
 & \stackrel{\mathclap{(M)}}{\le}C\EE\PP(D_{11}^{c}\cap\overline{D_{2}}^{c}\,|\,\delta(\tau_{4sK}))\bigg(\frac{4sK}{r}\bigg)^{\mu}\nonumber \\
 & \stackrel{(*)}{=}C\EE\PP(D_{11}^{c}\cap\overline{D_{2}}^{c}\,|\,\delta(\tau_{s/2}))\bigg(\frac{4sK}{r}\bigg)^{\mu}\nonumber \\
 & \stackrel{\mathclap{(M)}}{\le}C\EE\PP(D_{11}^{c}\,|\,\delta(\tau_{s/2}))\frac{1}{\log\ell}\bigg(\frac{4sK}{r}\bigg)^{\mu}\nonumber \\
 & \stackrel{(*)}{=}C\PP(D_{11}^{c})\frac{1}{\log\ell}\bigg(\frac{4sK}{r}\bigg)^{\mu}\nonumber \\
 & \le C\bigg(\frac{\log^{5}(\ell)}{s/2}\bigg)^{\mu}\frac{1}{\log\ell}\bigg(\frac{4sK}{r}\bigg)^{\mu}.\label{eq:small n D11 D12}
\end{align}
Here in the inequalities marked by $(M)$ we use the strong Markov
property. In the first to claim that conditioning on $\delta(\tau_{4sK})$
makes $D_{12}$ independent of $D_{11}$ and $\overline{D_{2}}$,
and to estimate its probability using Corollary \ref{cor:Lawler}.
In the second inequality marked by $(M)$ we used that conditioning
on $\delta(\tau_{s/2})$ makes $D_{11}$ and $\overline{D_{2}}$ independent,
and estimated $\PP(\overline{D_{2}}^{c}\,|\,\delta(\tau_{s/2}))\le1/\log\ell$
by the same ball hitting estimates for random walk on $\ZZ^{2}$ which we already used several times. 
In the three equalities marked by $(*)$ we used the conditional expectation
formula. In the first we added a conditioning over $\delta(\tau_{4sK})$.
In the second we integrated the conditioning over $\delta(\tau_{4sK})$
and immediately added a conditioning over $\delta(\tau_{s/2})$. And
in the third we integrated the conditioning over $\delta(\tau_{s/2})$. 

Let us wrap it up. From (\ref{eq:small n D1}), (\ref{small n D2}),
(\ref{eq:n small D1 D2 D11 D12}) and (\ref{eq:small n D11 D12})
we get
\begin{align*}
\lefteqn{{\EE(\mathcal{P}(X(T_{r}))\mathcal{C}(X(T_{r})))}}\qquad\\
 & \le Ce^{-c\log^{5/4}(\ell)}\bigg(\frac{\ell}{r}\bigg)^{\mu}+Ce^{-c\ell^{1/4}}\bigg(\frac{\log^{5}(\ell)}{r}\bigg)^{\mu}\\
 & \qquad+\;C\bigg(\frac{\log^{5}(\ell)}{s/2}\bigg)^{\mu}\frac{1}{\log\ell}\bigg(\frac{4sK}{r}\bigg)^{\mu}\\
 & \le C\log(\ell)^{5\mu-1}r^{-\mu}.
\end{align*}
As we assumed $\mu<\frac{1}{24}$, and since $\ell>|q|^{1/5}$, we
get that this is at most $\log(|q|)^{-3/4}$. Multiplying by $r^{\mu}$
and then taking $k\to\infty$ (recall again that $r$ was a shorthand
for $r_{k}$) we get that $h(q,\uu{n})\le\log^{-3/4}|q|$. Since the condition
that $\alpha_{\uu{w}}(q)=0$ for all $\uu{w}$ with $\frac{1}{2}\ell<|\uu{w}|\le\ell$
but $\beta_{\uu{v}\uu{w}}(q)\ne0$ for some $\uu{v}\prec \uu{w}$ and $|\uu{w}|=\ell$ is also
satisfied for all neighbours of $(q,\uu{n})$ (because $|\uu{n}|<\log^{2}|q|$,
$\ell>c|q|^{1/5}$ and $q$ is sufficiently large) we get that $h$
has the same estimate for all the neighbours of $(q,\uu{n})$, so $|\nabla h(q,\uu{n})|\le\log^{-3/4}|q|$.
\end{proof}
\begin{cor}
$\nabla h\in c_{0}$.
\end{cor}

\begin{proof}
If $|(q,\uu{n})|$ is large then either $|\uu{n}|$ is large or $|q|$ is large.
If $|\uu{n}|$ is large, use lemma \ref{lem:n big}. Otherwise use lemma
\ref{lem:n small}.
\end{proof}

Finally, we need to show that $h$ is nonconstant. This will follow from the following lemma.
\begin{lem} $|h(1,\uu{v})|\approx |v|^\mu$.
\end{lem}
\begin{proof} Since $h$ is nonnegative and harmonic we may assume without loss of generality that $\uu{v}$ is sufficiently large. Since Corollary \ref{cor:h < n^eta} gives an upper bound, we need only give a lower bound. Since $h$ is defined (\ref{eq:def h}) as the limit of $r_k^\mu \EE(\mathcal{P}(X(T_{r_k}))\mathcal{C}(X(T_{r_k})))$, it is enough to find an event with reasonably large probability where $\mathcal P$ and $\mathcal C$ are both large. This event is, more-or-less, the event $E$ that the associated random walk $\delta$, up to the time when it exits $B_{r_k}$ always satisfies that $|\delta(s)|>\frac1K|\delta(t)|$ for all $s>t$.

  We use Lemma \ref{lem:push Z2} and Corollary \ref{cor:Lawler}. Since the event $D$ of Corollary \ref{cor:Lawler} is exactly the event $E^-$ of Lemma \ref{lem:push Z2} and since our event $E$ is sandwiched between the events $E^+$ and $E^-$ of Lemma \ref{lem:push Z2}, we get that $\PP(E)\approx (|\uu{v}|/r_k)^\mu$. We now consider $\mathcal P$ and $\mathcal C$. As for $\mathcal P$, the event $E$, together with the fact that we start our random walk with $\beta\equiv 0$ gives that $\phi(X(T_{r_k});v)=0$ for all $v$, so $\mathcal{P}(X(T_{r_k}))=1$.

  To estimate $\mathcal C$ fix one $s$ and one $\uu{w}\in B_{2s}(\uu{0})\setminus B_s(\uu{0})$. If there exists a $\uu{v}$ for which $\beta_{\uu{v}\uu{w}}\ne 0$ then it must be the case that $\delta$ passed through $w$ at some time. An argument identical to that of Corollary \ref{cor:Bs gamma} then shows that the probability that a ball of radius $\ell$ around $w$ has $\alpha$ identically zero on it is at most $(1-c)^\ell$ for some $c>0$.

  Let $D_s$ be the event that $\psi(X(T_{2sK});s)>s^{1/4}$. The argument just explained gives that $\PP(D_s)\le C\exp(-cs^{1/4})$ (recall the definition of $\psi$, (\ref{eq:def Psi})). This allows to estimate $\PP(D_s\cap E)$ by simply dropping all parts of $E$ before $\tau_{2sK}$. The behaviour after $\tau_{2sK}$ is independent of the event $D_s$ and we get
  \[
  \PP(D_s\cap E)\le \PP(D_s)\cdot C\Big(\frac{2sK}{r_k}\Big)^\mu\le
  C\exp(-cs^{1/4})\Big(\frac{s}{r_k}\Big)^\mu.
  \]
  Summing over $s$ gives
  \[
  \PP\bigg(E\cap\bigcup_{s\ge |\uu{v}|/K}D_s\bigg)\le C\exp(-c|\uu{v}|^{1/4})\Big(\frac{|\uu{v}|}{r_k}\Big)^\mu.
  \]
  Finally notice that under $E$ there is no difference between $D_s$ and $\psi(X(T_{r_k});s)>s^{1/4}$ because $E$ requires that once $\delta$ exits the ball of radius $2sK$ it never goes back to the radius of size $2s$, so it cannot affect $\psi$ and $\psi(X(T_{2sK});s)=\psi(X(T_{r_k});s)$. Thus the event $E_2\coloneqq E\setminus\bigcup D_s$ satisfies $\PP(E_2)\ge c(|\uu{v}|/r_k)^\mu$ for $\uu{v}$ sufficiently large and under it $\mathcal P=1$ and $\mathcal C\ge c$. The lemma is thus proved.
\end{proof}
\begin{prop}\label{prop:liouville}
Our group $G$, with same set of generators $S$, is Liouville.
\end{prop}

The proof is similar to the proof that $\ZZ_2\wr\ZZ^2$ is Liouville, but let us do it in detail nonetheless.

\begin{proof}
  Let $X$ be lazy random walk on $\Cay(G,S)$ (recall the definition of $S$ (\ref{eq:def S})). The projection of $X$ to $\mathbb{Z}^2$ is a lazy simple random walk, hence recurrent. Let $\tau_k$ be the $k^{\textrm{th}}$ time the projection of $X$ returns to $\uu 0$ and define $Y$ by $X(\tau_k)=(Y(k),\uu{0})$. Then $Y$ is an random walk on $Q$. Note that $Y$ is infinitely supported (this is the only place in the paper where infintely supported random walks are used). It is straightforward to check that $Y$ is lazy, symmetric and that its support generates $Q$.

Let $h$ be a bounded harmonic function on $G$. Define $h_0$ on $Q$ using $h_0(q)=h(q,\uu{0})$. We now claim that $h_0$ is harmonic on $Q$ (with respect to the walk $Y$). But this is an immediate corollary from the optional stopping theorem because $h_0(Y(1))=h(X(\tau_1))$ so $\EE^q h_0(Y(1))=\EE^{(q,\uu{0})}h(X(\tau_1))=h(q,\uu{0})=h_0(q)$.



\begin{lem}\label{lem:central} Let $H$ be a group and $Y$ a
lazy, symmetric random walk on $H$ whose support generates
$H$. Let $z\in H$ be central with $z^2=1$, and let
$h$ be a bounded harmonic function on $H$. Then
$h(gz)=h(g)$ for all $g\in H$.
\end{lem}

We remark that the condition $z^2=1$ is not necessary, the lemma holds without it, but it simplifies the proof slightly.
\begin{proof}
  Let $k$ be such that $\PP(Y(k)=z)>0$ (it exists since the support of $Y$ generates $H$). Let $\eps:=\min(\PP(Y(k)=z),\PP(Y(k)=1))$ which is positive since $Y$ is lazy. Let $Y_1$ and $Y_2$ be two random walks starting from $g$ and $gz$ respectively, each $k$ times faster than $Y$ (i.e.~$Y_1(1)\sim Y(k)$, $Y_1(2)\sim Y(2k)$ etc., and similarly for $Y_2$) and couple them as follows. If at some time $t$ we have $Y_1(t)=Y_2(t)$ then they perform the same steps, so this property is preserved forever. If not, first throw a coin the succeeds with probability $2\eps$. If the coin succeeds, either $Y_1(t+1)=Y_1(t)$ and $Y_2(t+1)=Y_2(t)z$ or vice versa (choose between the two possibilities with equal probability). If the coin fails, both $Y_1$ and $Y_2$ do the same step, which is sampled after removing probability $\eps$ from both $1$ and $z$ and renormalizing. Clearly, this is a valid coupling.

  Now, $Y_1(0)=zY_2(0)$ and this is preserved until the first time the coin succeeds, at which time we would get $Y_1(t)=Y_2(t)$ (here is where we used that $z$ is central and $z^2=1$) and this will persist forever. The probability that it has not happened by time $t$ is $(1-\eps )^t$. Hence
  \begin{equation*}
  h(g)-h(gz)=\EE(h(Y_1(t))-h(Y_2(t)))\le(1-\eps)^t\max|h|\to 0.\qedhere
  \end{equation*}
\end{proof}

Returning to the proof of Proposition \ref{prop:liouville},
we apply Lemma \ref{lem:central} to $Q$ and to each commutator $[a_w,a_v]$. These are
central involutions by the defining relations of $Q$. Hence $h_0$ is invariant
under right multiplication by the subgroup $Z$ they generate. Therefore
$h_0=\bar h\circ\pi$, where $\pi:Q\to Q/Z$ is the quotient map.

Now $\bar h$ is a function on $Q/Z\cong \ZZ_2^{\ZZ^2}$ and is harmonic with respect to $\pi\circ Y$. Hence we may apply Lemma \ref{lem:central} again, this time to the group $Q/Z$ and the generators $a_{\uu{v}}$ and get that $\overline h$ is constant, which means that $h_0$ is constant as well. Thus $h$ is a bounded harmonic function on $G$ which is constant on $(q,\uu{0})$. Applying the optional stopping theorem one last time shows that $h$ is constant.
%
%
\end{proof}

\subsection*{AI declaration} All the research and most of the writing for this project was done in 2021-23. We used AI when polishing the paper to find better references and typos, and for the (standard) Proposition \ref{prop:liouville}.


\end{document}